\documentclass[preprint,12pt,a4paper,nopreprintline,numbers]{elsarticle}
\journal{Journal of Functional Analysis}
\usepackage{lmodern}
\usepackage{amsmath,amssymb,amsthm,booktabs,tabularx}
\usepackage[margin=28mm]{geometry}
\usepackage[hidelinks]{hyperref}
\allowdisplaybreaks[1]
\newcommand{\dd}{\,d}
\newtheorem{theorem}{Theorem}[section]
\newtheorem{lemma}[theorem]{Lemma}
\newtheorem{proposition}[theorem]{Proposition}

\numberwithin{equation}{section}

\newcommand{\R}{\mathbb R}

\newcommand{\F}{\mathcal F}
\newcommand{\HH}{\mathcal H_a^{(n)}}
\newcommand{\norm}[1]{\left\lVert#1\right\rVert}

\begin{document}
\begin{frontmatter}
\title{Sharp Hermite projection estimates in the Hardy class and Gaussian decay for the harmonic oscillator}
\author{Longben Wei}
\author{Ya Qiu}
\author{Hui Xu}
% TODO: Replace with each author's affiliation and email before submission.
% Use \ead{...} immediately after the corresponding \author{...}.
% Original placeholder: author@example.org

\begin{abstract}
Suppose that a function and its Fourier transform on \(\R^n\) are bounded by the same subcritical Gaussian. At the optimal exponential rate we determine the least polynomial power in the norm of a single Hermite projection. It is \(-1/4\) in dimension one and \((n-1)/4\) in every dimension \(n\ge2\), with the endpoint attained in the upper estimate. The proof combines a joint estimate for spherical harmonic coefficients with a Fourier eigenfamily whose parameter derivative suppresses the Bessel turning-point contribution. As an application, we prove a sharp Gaussian bound for the sum of the absolute values of the Hermite projections. This gives the optimal Gaussian decay for the harmonic oscillator uniformly in time in every dimension.
\end{abstract}

\end{frontmatter}

\section{Introduction}\label{sec:intro}
	
	Suppose that \(f\in L^2(\R^n)\) and its Fourier transform satisfy
	\begin{equation}\label{hardy}
		|f(x)|\le M e^{-a|x|^2/2},\qquad
		|\widehat f(\xi)|\le M e^{-a|\xi|^2/2},
		\qquad 0<a<1 .
	\end{equation}
	We use the unitary normalization
	\[
	\widehat f(\xi)
	=(2\pi)^{-n/2}\int_{\R^n}f(x)e^{-ix\cdot\xi}\,dx
	\]
	and the inner product \((f,g)=\int f\overline g\).
	Write \(\HH\) for the space of functions satisfying
	\eqref{hardy} almost everywhere, and \(M_a(f)\) for the least
	admissible \(M\). Both members of such a Fourier pair belong to
	\(L^1\cap L^2\). In pointwise identities we use their continuous
	representatives given by Fourier inversion.
	
	Under our Fourier normalization, Hardy's uncertainty principle \cite{H}
	gives the critical value \(a=1\) when the same Gaussian bound is imposed
	on \(f\) and \(\widehat f\). If \(a>1\), these bounds force \(f=0\),
	while for \(a=1\) the only solutions are scalar multiples of
	\(e^{-|x|^2/2}\).

For \(g(x)=e^{-i|x|^2/2}f(x)\), the free Schr\"odinger kernel gives
\[
 |g(x)|=|f(x)|,\qquad |(e^{i\Delta/2}g)(x)|=|\widehat f(x)|.
\]
Thus \eqref{hardy} gives Gaussian bounds at times \(0\) and \(1/2\).
Cowling, Escauriaza, Kenig, Ponce and Vega \cite{CEKPV} used convexity
between two times in their real-variable proof of Hardy's theorem.

We recall the notation for Hermite expansions (see \cite[Chapter~1]{Th}).
For \(k\in\mathbb N_0\), let
\[
 H_k(x)=(-1)^k e^{x^2}\frac{d^k}{dx^k}e^{-x^2},
 \qquad
 \phi_k(x)=\frac{H_k(x)e^{-x^2/2}}{\pi^{1/4}\sqrt{2^k k!}}.
\]
For \(\alpha\in\mathbb N_0^n\), set
\[
 \Phi_\alpha(x)=\prod_{j=1}^n\phi_{\alpha_j}(x_j),
 \qquad |\alpha|=\sum_{j=1}^n\alpha_j.
\]
The functions \(\Phi_\alpha\) form an orthonormal basis of \(L^2(\R^n)\)
and satisfy \(H\Phi_\alpha=(2|\alpha|+n)\Phi_\alpha\), where
\(H=-\Delta+|x|^2\). Thus every \(f\in L^2(\R^n)\) admits the expansion
\[
 f=\sum_{\alpha\in\mathbb N_0^n}(f,\Phi_\alpha)\Phi_\alpha
   =\sum_{k=0}^\infty P_k f
 \quad\text{in }L^2(\R^n),
\]
where
\[
 P_k f=\sum_{|\alpha|=k}(f,\Phi_\alpha)\Phi_\alpha
\]
is the orthogonal projection onto the eigenspace of \(H\)
with eigenvalue \(E_k=2k+n\).

In the subcritical range \(0<a<1\) considered here,
every Hermite function \(\Phi_\alpha\) satisfies \eqref{hardy}.
	Indeed, \(\Phi_\alpha(x)=p_\alpha(x)e^{-|x|^2/2}\) for some polynomial
	\(p_\alpha\), so
	\[
	  e^{a|x|^2/2}|\Phi_\alpha(x)|
	  = |p_\alpha(x)|e^{-(1-a)|x|^2/2}
	\]
	is bounded. 
	Since \(\widehat{\Phi_\alpha}=(-i)^{|\alpha|}\Phi_\alpha\),
	the same bound holds for its Fourier transform. Thus the space \(\HH\) contains the linear span of the Hermite functions and is	infinite-dimensional.
	
	How rapidly must the Hermite coefficients of a function decay if both the function and its Fourier transform satisfy the Gaussian
	bounds \eqref{hardy}? In dimension one, Vemuri \cite{V} obtained
	the sharp estimate
	\[
	  |(f,\phi_k)|
	  \le C_a M_a(f)(1+k)^{-1/4}e^{-tk},
	  \qquad a=\tanh(2t).
	\]
	Earlier work of Janssen and van Eijndhoven \cite{JE}
	related the decay of Hermite coefficients to time-frequency
	localization in spaces of type \(W\).
	
	Garg and Thangavelu \cite{GT} studied the corresponding question
	in higher dimensions. By orthogonality,
    \[
      \norm{P_k f}_2^2=\sum_{|\alpha|=k}|(f,\Phi_\alpha)|^2.
    \]
    The higher-dimensional problem is therefore to determine how rapidly
	this projection norm must decay as \(k\to\infty\) under
	\eqref{hardy}.
	\begin{equation}\label{params}
		a=\tanh(2t),\qquad
		q=e^{-2t}=\sqrt{\frac{1-a}{1+a}}.
	\end{equation}
	In higher dimensions, the multiplicity of the eigenvalue \(E_k\)
	grows with \(k\), and the projection norm involves all Hermite
	coefficients at that level. The need to control these coefficients
	simultaneously makes the sharp estimate more difficult to obtain.
	Garg and Thangavelu \cite[Theorem~1.2]{GT} addressed this problem
	and proved that
	\begin{equation}\label{old}
	  \norm{P_k f}_2 \le C E_k^{(n-2)/4}e^{-tE_k/2}
	\end{equation}
	under the additional assumption that the same Gaussian bound holds
	for every partial Fourier transform of \(f\).
	They conjectured that \eqref{old} holds for every \(f\) satisfying
	\eqref{hardy} alone. We show that, for every \(n\ge2\), passing to
	the full Hardy class increases the optimal polynomial exponent at
	the rate \(e^{-tE_k/2}\) from \((n-2)/4\) to \((n-1)/4\).
	
	Garg and Thangavelu also proved \eqref{old} for \(O(n)\)-finite
	functions satisfying \eqref{hardy} \cite[Theorem~1.4]{GT}.
	Such functions have only finitely many spherical harmonic degrees
	in their angular expansion. To prove optimality in the full Hardy
	class, we construct a function with infinitely many spherical
	harmonic degrees for which every exponent below \((n-1)/4\) fails.

More recently, Achar, Chaurasia and Manna
\cite[Theorems~1.7 and~1.8]{ACM} established estimates for Hermite
projections in weighted Hardy classes in terms of the Young conjugates
of suitable weight functions. They also considered the classical Hardy
class in higher dimensions. Under \eqref{hardy}, their coefficient
estimate \cite[Theorem~3.4]{ACM} reads, after normalizing \(M_a(f)=1\),
\[
  |(f,\Phi_\alpha)|\lesssim_{n,t}
  n^{|\alpha|}|\alpha|^{(n-2)/4}e^{-t|\alpha|},
  \qquad |\alpha|\ge1.
\]
Since there are \(\binom{k+n-1}{n-1}\asymp_n k^{n-1}\) multi-indices
of length \(k\ge1\), summing the squared bounds at level \(k\) gives
\[
  \norm{P_k f}_2\lesssim_{n,t}
  k^{(3n-4)/4}e^{-(t-\log n)k}.
\]
The factor \(n^k\) entails an exponential loss in every dimension
\(n\ge2\). The optimal decay rate for a single Hermite projection
under \eqref{hardy} thus remained undetermined.

Our main result determines both the optimal exponential rate and
the least polynomial exponent at that rate.

\begin{theorem}\label{main}
Let \(n\ge1\), \(0<a<1\), \(a=\tanh(2t)\), and set
\[
 \beta_n=\begin{cases}-1/4,&n=1,\\(n-1)/4,&n\ge2.\end{cases}
\]
For every \(f\in\HH\) and \(k\ge0\),
\[
 \norm{P_k f}_2\le C_{n,a}M_a(f)(1+k)^{\beta_n}e^{-tE_k/2}.
\]
For each such \(n,a\) there is a single \(f\in\HH\) such that
\[
 \sup_{k\ge0}(1+k)^{-\beta}e^{tE_k/2}\norm{P_k f}_2=\infty
 \qquad\text{for every }\beta<\beta_n.
\]
When \(n\ge2\) this function can be chosen real with \(\widehat f=f\).
Moreover, replacing \(t\) by any \(\tau>t\) makes the estimate fail for every fixed polynomial power.
\end{theorem}
Set \(s_a=\tfrac12\operatorname{arctanh}(a/2)\). Since
\(s_a<t=\tfrac12\operatorname{arctanh}(a)\), the factor
\(e^{-s_aE_k/2}\) decays more slowly than \(e^{-tE_k/2}\).
To compare the estimates, we write them in the form
\[
  \norm{P_k f}_2 \lesssim E_k^\gamma e^{-\tau E_k/2},
\]
where the implicit constant may depend on \(f\). The table below compares the previously known pairs \((\gamma,\tau)\)
with the optimal pair obtained here for the full Hardy class.
In the \(O(n)\)-finite case, the implicit constant may depend on the
spherical harmonic degrees occurring in the angular expansion of \(f\).
	
	\begin{center}
		\small
		\setlength{\tabcolsep}{4pt}
        \renewcommand{\arraystretch}{1.18}
        \begin{tabularx}{\linewidth}{@{}lXcc@{}}
			\toprule
			Result & Hypotheses in addition to \eqref{hardy}
			& \(\gamma\) & \(\tau\)\\
			\midrule
			\cite[Thm.~1.1]{GT}
			& \(n=1\) & \(-1/4\) & \(t\)\\
			\cite[Thm.~1.2]{GT}
			& Gaussian bounds on all partial transforms
			& \((n-2)/4\) & \(t\)\\
			\cite[Thm.~1.3]{GT}
			& none & \((n-1)/2\) & \(s_a\)\\
			\cite[Thm.~1.4]{GT}
			& \(O(n)\)-finiteness & \((n-2)/4\) & \(t\)\\
			From \cite[Thm.~3.4]{ACM}
            & none \((n\ge2)\) & \((3n-4)/4\) & \(t-\log n\)\\
            \midrule
            Theorem~\ref{main}
			& none & \(\beta_n\) & \(t\)\\
			\bottomrule
		\end{tabularx}
	\end{center}

At the optimal exponential rate, the sharp polynomial exponent for
the full Hardy class exceeds that in \eqref{old} by \(1/4\) in
every dimension \(n\ge2\).

Neyt, Toft and Vindas \cite{NTV25,NTV} used Hermite coefficients
to characterize function spaces defined by time-frequency bounds
approaching the critical Gaussian. Toft and Gumber \cite{TG}
characterized Pilipovi\'c spaces through bounds on suitable partial
fractional Fourier transforms.

A related question concerns the persistence of Gaussian decay
under the harmonic-oscillator evolution. Consider the Cauchy problem for the Hermite Schr\"odinger equation
\[
  i\partial_s u=(-\Delta+|x|^2)u,\qquad u(0)=f,
\]
and denote its solution by \(u(s)=U_n(s)f=e^{-isH}f\).
In view of the identity \(U_n(\pi/4)=e^{-in\pi/4}\F\),
the assumption \eqref{hardy} can be rewritten as
\[
  |u(0,x)|\le Me^{-a|x|^2/2},\qquad
  |u(\pi/4,x)|\le Me^{-a|x|^2/2}.
\]
We are interested in the largest \(b>0\) for which these
two estimates imply
\[
  \sup_{s\in\R}|u(s,x)|\le C_{n,a}Me^{-b|x|^2/2}.
\]
As in \eqref{params}, let \(t\) be determined by \(a=\tanh(2t)\)
and set
\[
  \rho=\tanh t=\frac{a}{1+\sqrt{1-a^2}}.
\]
We shall prove that the optimal value of \(b\) is \(\rho\),
independently of the dimension.

\begin{theorem}\label{thm:flow}
Let \(n\ge1\), \(0<a<1\) and \(f\in\HH\). Then
\begin{equation}\label{eq:flow}
  \sup_{s\in\R}M_\rho(U_n(s)f)
  \le C_{n,a}M_a(f).
\end{equation}
More precisely, for every \(x\in\R^n\),
\begin{equation}\label{eq:absflow}
  \sum_{k=0}^\infty |P_kf(x)|
  \le C_{n,a}M_a(f)e^{-\rho|x|^2/2}.
\end{equation}
The exponent \(\rho\) is optimal in both
\eqref{eq:flow} and \eqref{eq:absflow}.
\end{theorem}
In \eqref{eq:absflow}, the absolute value is taken after
projection onto each Hermite eigenspace. In particular,
since \(\widehat{P_k f}=(-i)^kP_k f\), for every sequence
\(\{m_k\}_{k\ge0}\) satisfying \(|m_k|\le1\), we have
\[
  M_\rho\left(\sum_{k=0}^\infty m_kP_kf\right)
  \le C_{n,a}M_a(f).
\]
Taking \(m_k=e^{-isE_k}\) gives \eqref{eq:flow}.

The question of Gaussian decay under the Hermite evolution
was raised by Vemuri \cite{V} in dimension one.
More precisely, Vemuri \cite[Theorem~3.1]{V} proved that
for every \(0<b<\rho\),
\[
  \sup_{s\in\R}M_b(U_1(s)f)
  \le C_{a,b}M_a(f),
\]
and conjectured that the estimate remains valid at the
endpoint \(b=\rho\).

Subsequently, Kulikov, Oliveira and Ramos
\cite[Theorem~1.1]{KOR} obtained the endpoint Gaussian
decay in arbitrary dimensions, except at a discrete set
of times. In our normalization, this exceptional set is
given by
\[
  \mathcal E=\frac{\pi}{8}+\frac{\pi}{4}\mathbb Z.
\]
In dimension one, Radchenko and Ramos
\cite[Theorem~1]{RR} settled Vemuri's conjecture by
establishing sharp weighted Hermite sum estimates.
For the corresponding problem with different Gaussian
decay rates for \(f\) and \(\widehat f\), we refer to
Chaurasia \cite{Ch}. Related results on sharp Gaussian
decay for oscillator Hamiltonians were obtained by
Cassano and Fanelli \cite{CF}.

The following table compares the known results with
Theorem~\ref{thm:flow} in terms of the Gaussian exponent
\(b\), the dimension \(n\), and the times \(s\) for which
\(M_b(U_n(s)f)<\infty\) under \eqref{hardy}.
All times are expressed in our normalization.

\begin{center}
  \small
  \setlength{\tabcolsep}{4pt}
  \renewcommand{\arraystretch}{1.18}
  \begin{tabularx}{\linewidth}{@{}Xccc@{}}
    \toprule
    Result & Dimension & Exponent \(b\) & Times \(s\)\\
    \midrule
    Vemuri \cite[Thm.~3.1]{V}
    & \(n=1\) & \(0<b<\rho\) & \(\R\)\\
    Kulikov, Oliveira and Ramos \cite[Thm.~1.1]{KOR}
    & \(n\ge1\) & \(\rho\) & \(\R\setminus\mathcal E\)\\
    Radchenko and Ramos \cite[Thm.~1]{RR}
    & \(n=1\) & \(\rho\) & \(\R\)\\
    \midrule
    Theorem~\ref{thm:flow}
    & \(n\ge1\) & \(\rho\) & \(\R\)\\
    \bottomrule
  \end{tabularx}
\end{center}

Thus Theorem~\ref{thm:flow} extends the endpoint estimate
of Radchenko and Ramos to higher dimensions and covers
the exceptional times left open by Kulikov, Oliveira and
Ramos. Moreover, \eqref{eq:absflow} gives the stronger
absolute summability estimate for Hermite projections.

We conclude this introduction by discussing the connection
between our proof and the work of Escauriaza, Kenig, Ponce
and Vega. These authors studied uniqueness for
Schr\"odinger equations under decay assumptions at two
distinct times \cite{EKPV06} and established logarithmic
convexity estimates for Gaussian-weighted norms of solutions
with suitable potentials \cite{EKPVJ}.

In the proof of Theorem~\ref{thm:flow}, we distinguish
between times near and away from
\[
  D=\frac{\pi}{4}\mathbb Z.
\]
Near \(D\), we apply the weighted \(L^2\) inequality of
Xu, Wei and Duan \cite[Theorem~1.5, (17)]{XWD}, which
follows via the lens transform from the logarithmic
convexity theorem of Escauriaza, Kenig, Ponce and Vega
\cite[Theorem~2]{EKPV08}. This yields a Gaussian exponent
strictly larger than \(\rho\), allowing us to pass from
weighted \(L^2\) estimates to pointwise estimates.
Away from \(D\), we reduce the problem to dimension one
and apply the weighted Hermite sum estimates of Radchenko
and Ramos \cite{RR}.

It is interesting to compare this argument with that of
Kulikov, Oliveira and Ramos
\cite[Lemma~3.1 and the proof of Theorem~1.1]{KOR},
who used the sharp Gaussian estimate of Escauriaza, Kenig,
Ponce and Vega \cite[Theorem~3]{EKPV10}.
In their argument, the improvement over \(\rho\) required
to pass from weighted \(L^2\) estimates to pointwise
estimates vanishes precisely at the times in \(\mathcal E\).
At these exceptional times, however,
\[
  |\sin(2s)|=|\cos(2s)|=\frac1{\sqrt2},
\]
so that both Mehler kernels arising in our dimension
reduction are uniformly bounded in amplitude. This allows
us to obtain the endpoint estimate also at every
\(s\in\mathcal E\).

\medskip
\noindent
\textbf{Outline of the proofs.}
We briefly describe the main ideas behind the proofs of
Theorems~\ref{main} and~\ref{thm:flow}.

For the upper bound in Theorem~\ref{main}, we begin with the
spherical harmonic expansion of \(f\) and expand each radial
component in terms of Laguerre functions. In this way, the
estimate for \(\norm{P_kf}_2\) reduces to a square sum of
radial Fourier coefficients indexed by the spherical harmonic
degree \(h\) and the radial index \(j\), subject to the relation
\(h+2j=k\).

The generating formula for Laguerre polynomials allows us to
express these coefficients as Taylor coefficients of a family
of holomorphic functions. The two Gaussian bounds in
\eqref{hardy} give two integral representations of each
generating function. Combining these representations, we
extend the generating functions to a larger disk whose radius
determines the exponential decay rate in Theorem~\ref{main}.

The main difficulty lies in obtaining the optimal polynomial
exponent. A direct application of Cauchy's estimates leads to
a loss which grows exponentially with the spherical harmonic
degree near the imaginary axis. We remove this loss by applying
the maximum modulus principle to suitably modified generating
functions. We then retain the angular dependence of the
resulting pointwise estimates in Cauchy's integral formula.

A further difficulty arises when summing over the spherical
harmonic indices. The radius minimizing the radial factor in
Cauchy's estimate depends on \(h\) and \(j\), whereas Parseval's
identity on the sphere provides a joint estimate for all
spherical harmonic components at a common radius. To overcome
this difficulty, we establish a joint estimate for the
generating functions. For small radial indices, we use
holomorphy to allow each coefficient to be estimated on its
own minimizing circle. For the remaining indices, we group
nearby spherical harmonic degrees so that a common circle
can be used within each group at a uniformly bounded cost.
Summing the resulting estimates gives the desired polynomial
exponent.

To establish optimality, a complex Gaussian suffices to prove
the sharpness of the exponential decay rate in every dimension
and of the polynomial exponent in dimension one. The
higher-dimensional polynomial exponent requires a different
construction. For each sufficiently large spherical harmonic
degree \(h\), we construct a family of Fourier eigenfunctions
involving Bessel functions and compute their Hermite projections
explicitly. The first nonzero projection, corresponding to
the radial index \(j=0\), is the largest after multiplication
by the exponential weight. However, normalization in the Hardy
class entails a loss of \(h^{1/6}\) due to the behavior of the
Bessel function near its turning point.

To recover this factor, we take a suitable linear combination
of each function and its derivative with respect to a parameter.
The resulting cancellation at the turning point improves the
Gaussian bound while preserving the size of the first nonzero
projection. Finally, we choose spherical harmonics with
sufficiently small supremum norms and combine the normalized
functions of distinct spherical harmonic degrees to obtain
a single real-valued function \(f\in\HH\) satisfying
\(\widehat f=f\) for which every smaller polynomial exponent
fails.

For Theorem~\ref{thm:flow}, the starting point is the identity
\[
  U_n(s)f(x)=\sum_{k=0}^\infty e^{-iE_ks}P_kf(x).
\]
Since the eigenvalues \(E_k=2k+n\) are distinct integers,
the absolute sum in \eqref{eq:absflow} coincides with the
Wiener norm of the periodic function
\(s\mapsto U_n(s)f(x)\). This observation allows us to
localize the problem in time. Near the times in \(D\), we
combine the Gaussian-weighted \(L^2\) estimate of Xu, Wei
and Duan \cite{XWD} with the regularity furnished by
Theorem~\ref{main}. Away from \(D\), the tensor product
structure of the Hermite evolution and Mehler's formula
reduce the problem to a family of one-dimensional Hardy
class functions. Expanding these functions in a Fourier
series in time, we can then apply the weighted Hermite sum
estimate of Radchenko and Ramos \cite{RR}. The optimality
of the Gaussian exponent follows by computing the evolution
of the complex Gaussian used in the proof of
Theorem~\ref{main}.

\medskip
\noindent
\textbf{Organization of the paper.}
In Section~2, we prove the upper bound in Theorem~\ref{main}.
Section~3 is devoted to the optimality of both the exponential
decay rate and the polynomial exponent. In Section~4, we prove
Theorem~\ref{thm:flow} concerning Gaussian decay under the
Hermite evolution.

\medskip
\noindent
\textbf{Notation.}
Throughout the paper, \(\mathbb N_0=\{0,1,2,\ldots\}\) and
\(\mathbb S^{n-1}\) denotes the unit sphere in \(\R^n\), equipped
with the Euclidean surface measure \(d\sigma\).
We write \(\norm{\cdot}_p\) for the usual \(L^p\) norm, omitting
the underlying space whenever it is clear from the context.
For a function \(F\) holomorphic in a neighborhood of the origin,
we denote by \([z^j]F(z)\) the coefficient of \(z^j\) in its
Taylor expansion at zero, i.e.,
\[
  [z^j]F(z)=\frac{F^{(j)}(0)}{j!}.
\]
The letters \(C\) and \(c\) denote positive constants which may
vary from line to line. We write \(A\lesssim B\) if \(A\le CB\)
and \(A\asymp B\) if both \(A\lesssim B\) and \(B\lesssim A\).
The dependence of the implicit constants on parameters is
indicated by subscripts whenever necessary.
\section{Proof of the upper bound in Theorem~\ref{main}}

For \(n=1\), the assertion follows from the coefficient estimate
in the proof of \cite[Theorem~2.2]{V}. Henceforth, we assume
that \(n\ge2\) and \(f\in\HH\).

Garg and Thangavelu \cite[Section~5]{GT} made use of the
spherical harmonic expansion of a vector-valued Bargmann
transform in their proof of \cite[Theorem~1.4]{GT}.
In what follows, we start directly from the spherical harmonic
expansion of \(f\) and study the generating functions of the
corresponding radial Fourier coefficients.

Throughout this section, we write
\[
  M=M_a(f),\qquad d=\frac n2,\qquad
  b=\sqrt{1-a^2},\qquad q=\frac{b}{1+a}=e^{-2t}.
\]
All implicit constants are allowed to depend on \(n\).

\subsection{Spherical harmonic and Laguerre coefficients}

Write \(x=r\omega\), where \(r=|x|\) and
\(\omega\in\mathbb S^{n-1}\). Let \(d\sigma\) denote the Euclidean
surface measure on \(\mathbb S^{n-1}\), so that
\(dx=r^{n-1}\,dr\,d\sigma(\omega)\).
For each integer \(h\ge0\), let \(\mathcal Y_h\) be the space of
real spherical harmonics of degree \(h\), and put
\(D_h=\dim\mathcal Y_h\). Choose a basis
\(\{Y_{h,p}\}_{p=1}^{D_h}\) of \(\mathcal Y_h\) that is orthonormal
in \(L^2(\mathbb S^{n-1},d\sigma)\).

Write \(\ell=(h,p)\) and \(Y_\ell=Y_{h,p}\). For
\(g\in\{f,\widehat f\}\), define its spherical harmonic coefficients at radius \(r\) by
\[
  g_\ell(r)=\int_{\mathbb S^{n-1}}
    g(r\omega)Y_\ell(\omega)\,d\sigma(\omega).
\]
By Parseval's identity on the sphere and the Hardy bounds
\eqref{hardy}, for almost every \(r>0\) we have
\begin{equation}\label{e:circle}
  \sum_\ell \bigl|e^{ar^2/2}g_\ell(r)\bigr|^2
  =e^{ar^2}\int_{\mathbb S^{n-1}}
    |g(r\omega)|^2\,d\sigma(\omega)
  \le |\mathbb S^{n-1}|M^2 .
\end{equation}
For each spherical harmonic degree \(h\), set \(\alpha=h+d-1\),
where \(d=n/2\). The normalized Laguerre functions of convolution type
\[
  \ell_j^\alpha(r)
  =\left(\frac{2j!}{\Gamma(j+\alpha+1)}\right)^{1/2}
    e^{-r^2/2}L_j^\alpha(r^2),
  \qquad j\ge0,
\]
form an orthonormal basis of
\(L^2((0,\infty),r^{2\alpha+1}\,dr)\). Since
\(2\alpha+1=2h+n-1\), multiplication by \(r^h\) gives the radial
basis \(\{r^h\ell_j^\alpha(r)\}_{j\ge0}\) in
\(L^2((0,\infty),r^{n-1}\,dr)\). In polar coordinates, put
\[
  \Psi_{(h,p),j}(r\omega)
  =r^hY_{h,p}(\omega)\,\ell_j^\alpha(r).
\]
The functions \(\Psi_{(h,p),j}\) with \(h+2j=k\) and
\(1\le p\le D_h\) form an orthonormal basis of the eigenspace of
\(H\) corresponding to \(E_k=2k+n\); see \cite{Th}.

Writing \(c_{\ell,j}(g)=(g,\Psi_{\ell,j})\), we have
\[
  P_k f
  =\sum_{h+2j=k}\sum_{p=1}^{D_h}
    c_{(h,p),j}(f)\,\Psi_{(h,p),j}.
\]
Taking the squared \(L^2\) norm and using orthonormality, we see
that it suffices to prove
\begin{equation}\label{e:level}
  \|P_k f\|_2^2
  =\sum_{h+2j=k}\sum_{p=1}^{D_h}|c_{(h,p),j}(f)|^2
  \lesssim_{n,a} M^2 q^k(1+k)^{(n-1)/2}
\end{equation}
for \(k\ge1\). The case \(k=0\) follows from
\(\|P_0 f\|_2\le\|f\|_2\lesssim_{n,a}M\).

\subsection{A generating function for the radial Fourier coefficients}

To prove \eqref{e:level}, we first write \(c_{\ell,j}(g)\) as a
radial integral. For \(g\in\{f,\widehat f\}\) and \(\ell=(h,p)\),
integration in the angular variable gives
\begin{align*}
  c_{\ell,j}(g)
  &=\int_0^\infty g_\ell(r)\,\ell_j^\alpha(r)\,r^{h+n-1}\,dr\\
  &=\left(\frac{2j!}{\Gamma(j+h+d)}\right)^{1/2}
    \int_0^\infty g_\ell(r)e^{-r^2/2}
      L_j^\alpha(r^2)\,r^{h+n-1}\,dr .
\end{align*}
Thus \(c_{\ell,j}(g)\) is the \(j\)-th Fourier coefficient of
\(g_\ell\) with respect to the radial orthonormal basis
\(\{r^h\ell_i^\alpha(r)\}_{i\ge0}\) of
\(L^2((0,\infty),r^{n-1}\,dr)\). To simplify the calculations
and the subsequent analysis, we now put \(u=r^2/2\) and
\(m=h/2+d-1\). Since
\(r^{h+n-1}\,dr=2^m u^m\,du\), we obtain
\[
  c_{\ell,j}(g)
  =2^m\left(\frac{2j!}{\Gamma(j+h+d)}\right)^{1/2}
    I_{\ell,j}(g),
\]
where
\[
  I_{\ell,j}(g)
  =\int_0^\infty u^m e^{-u}L_j^\alpha(2u)\,
    g_\ell(\sqrt{2u})\,du .
\]

A key observation is that, for fixed \(\ell\) and \(g\), the Laguerre
generating formula gives a single holomorphic function \(B_\ell^g\)
whose \(j\)-th Taylor coefficient at zero is \(I_{\ell,j}(g)\) for
every \(j\ge0\). We can therefore use Cauchy's integral formula
to estimate each of these coefficients.

To construct \(B_\ell^g\), first set
\[
  A_\ell^g(z)
  =\int_0^\infty u^m e^{-zu}g_\ell(\sqrt{2u})\,du,
  \qquad \Re z>-a .
\]
By \eqref{e:circle}, \(|g_\ell(u)|\le
|\mathbb S^{n-1}|^{1/2}M e^{-au}\), so \(A_\ell^g\) is holomorphic
in this half-plane. For \(|w|<1\), define
\begin{equation}\label{Generating}
  B_\ell^g(w)
  =(1-w)^{-h-d}A_\ell^g\!\left(\frac{1+w}{1-w}\right).
\end{equation}
Indeed, the Laguerre generating identity
\cite[Eq.~18.12.13]{DLMF} gives
\[
  (1-w)^{-h-d}\exp\!\left(-u\frac{1+w}{1-w}\right)
  =e^{-u}\sum_{j=0}^\infty L_j^{h+d-1}(2u)w^j .
\]
Taking Taylor coefficients under the integral therefore yields
\begin{equation}\label{Generating1}
  B_\ell^g(w)=\sum_{j=0}^\infty I_{\ell,j}(g)w^j,
  \qquad |w|<1 .
\end{equation}

Indeed on \(|w|=r<1\) the real part of \((1+w)/(1-w)\) is at least \((1-r)/(1+r)\). Thus the Hardy bound supplies an integrable majorant uniform on the circle, and Fubini applies to Cauchy's coefficient integral.
Thus \(B_\ell^g\) is the generating function for the coefficients
\(I_{\ell,j}(g)\). We next derive two representations of \(B_\ell^f\)
and use them to extend it holomorphically beyond the unit disk.

\begin{lemma}\label{l:generating-continuation}
Let \(\ell=(h,p)\), \(b=\sqrt{1-a^2}\), and
\(q=b/(1+a)=\sqrt{(1-a)/(1+a)}\). For \(|w|<1\), the generating
function \(B_\ell^f\) has the two representations
\begin{equation}\label{e:fourierinversion}
  \begin{aligned}
    B_\ell^f(w)
    &=(1-w)^{-h-d}
      A_\ell^f\!\left(\frac{1+w}{1-w}\right)\\
    &=i^h(1+w)^{-h-d}
      A_\ell^{\widehat f}\!\left(\frac{1-w}{1+w}\right)
      =i^h B_\ell^{\widehat f}(-w).
  \end{aligned}
\end{equation}
Together these representations extend \(B_\ell^f\) holomorphically
to the disk
\[
  |w|<q^{-1}=\sqrt{\frac{1+a}{1-a}}.
\]
\end{lemma}

\begin{proof}
The first representation in \eqref{e:fourierinversion} is the
definition of \(B_\ell^f\). To obtain the second, recall that the
Hermite eigenspace corresponding to \(E_k=2k+n\) is spanned by
the functions \(\Phi_\alpha\) with \(|\alpha|=k\). Since
\(\widehat{\Phi_\alpha}=(-i)^k\Phi_\alpha\) for every such
\(\alpha\) (see \cite[Section~1]{GT}), the Fourier transform acts
on this eigenspace by the scalar \((-i)^k\). In particular,
\[
  \widehat{\Psi_{\ell,j}}=(-i)^{h+2j}\Psi_{\ell,j}.
\]
By Plancherel's identity, with the inner product linear in its
first argument,
\[
  c_{\ell,j}(f)
  =(\widehat f,\widehat{\Psi_{\ell,j}})
  =i^{h+2j}c_{\ell,j}(\widehat f).
\]
The factor relating \(c_{\ell,j}(g)\) to \(I_{\ell,j}(g)\) is
independent of \(g\). Hence
\[
  I_{\ell,j}(\widehat f)=(-i)^h(-1)^j I_{\ell,j}(f).
\]
Multiplying by \((-w)^j\) and summing over \(j\) gives
\(B_\ell^f(w)=i^h B_\ell^{\widehat f}(-w)\) for \(|w|<1\).
Substituting the definition of \(B_\ell^{\widehat f}(-w)\)
yields the second representation in \eqref{e:fourierinversion}.

We next determine where the two integral representations are
holomorphic. Since \(A_\ell^f(z)\) is holomorphic for \(\Re z>-a\),
the first representation is valid when \(w\ne1\) and
\[
  a+\Re\frac{1+w}{1-w}>0.
\]
Multiplying by \(|1-w|^2\), we obtain the equivalent condition
\[
  a|1-w|^2+1-|w|^2
  =1+a-(1-a)|w|^2-2a\Re w>0.
\]
For the second representation, replacing \(w\) by \(-w\) gives
\[
  1+a-(1-a)|w|^2+2a\Re w>0.
\]
Completing the square shows that the two domains are the disks
\[
  \left|w+\frac{a}{1-a}\right|<\frac{1}{1-a}
  \qquad\text{and}\qquad
  \left|w-\frac{a}{1-a}\right|<\frac{1}{1-a},
\]
respectively. On the first disk \(\Re(1-w)>0\), and on the second
\(\Re(1+w)>0\), so the corresponding powers of \(1-w\) and \(1+w\)
have holomorphic branches with value one at \(w=0\). Both disks
contain the unit disk, where the two representations agree by
\eqref{e:fourierinversion}. Their intersection is convex, so the
identity theorem shows that they agree throughout the intersection.
They therefore define a single holomorphic extension on the union.

Finally, if \(|w|<q^{-1}\), then \(1+a-(1-a)|w|^2>0\). The first
domain inequality thus holds when \(\Re w\le0\), and the second
holds when \(\Re w\ge0\). Hence the union contains the entire disk \(|w|<q^{-1}\), which
proves the claimed extension.
\end{proof}
For convenience, we carry out the coefficient estimates below on
the unit disk. We therefore rescale by \(y=qw\) and define the
normalized generating function
\[
  F_\ell(y)=\frac{B_\ell^f(y/q)}{\Gamma(m+1)q^{m+1}},
  \qquad |y|<1.
\]
By Lemma~\ref{l:generating-continuation}, \(F_\ell\) is holomorphic
on this disk.
\subsection{Reduction to a square sum and the choice of Cauchy circles}
Fix \(k\ge1\). As mention above our goal is to prove
\begin{equation*}
 \|P_k f\|_2^2
 =\sum_{h+2j=k}\sum_{p=1}^{D_h}|c_{(h,p),j}(f)|^2
 \lesssim_{n,a} M^2 q^k(1+k)^{(n-1)/2}.
\end{equation*}
Write \(L=k/2+d\). On this level \(m+1+j=L\), so rescaling
\(w=y/q\) gives \(I_{\ell,j}(f)=\Gamma(m+1)q^L[y^j]F_\ell(y)\).
Substituting this identity into the formula for the radial Fourier coefficient \(c_{\ell,j}(f)\) gives
\[
 c_{\ell,j}(f)=
 2^m\Gamma(m+1)\left(\frac{2\Gamma(j+1)}{\Gamma(j+h+d)}\right)^{1/2}
 q^L[y^j]F_\ell(y).
\]
To apply Stirling's formula below, factor the normalization at
\(\Gamma(j+2m+1)\). Since \(2m+1=h+n-1\) and \(k/2\le j+h\le k\),
\[
 \left(\frac{\Gamma(j+2m+1)}{\Gamma(j+h+d)}\right)^{1/2}
 \lesssim_n L^{(d-1)/2}.
\]
Thus the original coefficient satisfies
\begin{equation}\label{e:coef}
  |c_{\ell,j}(f)|
  \lesssim_{n,a} q^{k/2}L^{(d-1)/2}W_{m,j}
  \bigl|[y^j]F_\ell(y)\bigr|,
\end{equation}
where
\[
  W_{m,j}
  =2^m\Gamma(m+1)
   \sqrt{\frac{\Gamma(j+1)}{\Gamma(j+2m+1)}}.
\]
Since \(k\) is fixed, the factor \(q^{k/2}L^{(d-1)/2}\) is
independent of \(h,j,p\). Squaring \eqref{e:coef} and summing over
\(h+2j=k\), we obtain
\[
  \|P_k f\|_2^2
  \lesssim_{n,a} q^k L^{d-1}
  \sum_{h+2j=k}\sum_{p=1}^{D_h}
  W_{m,j}^2 \bigl|[y^j]F_{(h,p)}(y)\bigr|^2 .
\]
Since \(L\asymp_n 1+k\) and \(L^{d-1}\sqrt L=L^{(n-1)/2}\),
the proof of \eqref{e:level} reduces to the following lemma.

\begin{lemma}
\label{l:taylor-square-sum}
For every \(k\ge1\), with \(L=(k+n)/2\) and \(m=(h+n-2)/2\), we have
\begin{equation}\label{Main}
  \sum_{h+2j=k}\sum_{p=1}^{D_h}
  W_{m,j}^2 \bigl|[y^j]F_{(h,p)}(y)\bigr|^2
  \lesssim_{n,a} M^2\sqrt L .
\end{equation}
\end{lemma}

Fix \(h+2j=k\) and \(0<r<1\). Since \(F_\ell\) is holomorphic
in the unit disk, Cauchy's differentiation formula gives
\[
  [y^j]F_\ell(y)
  =\frac{F_\ell^{(j)}(0)}{j!}
  =\frac{1}{2\pi i}\int_{|y|=r}\frac{F_\ell(y)}{y^{j+1}}\,dy
  =r^{-j}\int_0^{2\pi}
    F_\ell(re^{i\theta})e^{-ij\theta}\,\frac{d\theta}{2\pi}.
\]
In view of this formula, the main task in proving \eqref{Main} is
to obtain a pointwise estimate for \(F_\ell(re^{i\theta})\) that
retains its dependence on \(\theta\) and allows us to sum over
the spherical harmonic indices.

\subsection{Pointwise estimates for the generating functions}

Throughout this subsection, write \(w=y/q\), \(S=1-|y|^2\), and
\(T=2|\Re y|\). We first estimate a single generating function
\(F_\ell\). Its two integral representations give a pointwise bound
throughout the unit disk, which the maximum modulus principle
improves near the imaginary axis.

\begin{lemma}\label{l:pointwise}
Let \(\ell=(h,p)\) and \(m=m_\ell=h/2+d-1\). For \(|y|<1\),
\begin{equation}\label{e:direct-pointwise}
  |F_\ell(y)|\lesssim_{n,a}\frac{M}{(bS+aT)^{m+1}}.
\end{equation}
In the region \(T\le(a/b)S\), we have the stronger estimate
\begin{equation}\label{e:lens-pointwise}
  |F_\ell(y)|\lesssim_{n,a}\frac{M}{|1+y^2|^{m+1}}.
\end{equation}
In particular, for \(0\le r<1\),
\[
  |F_\ell(\pm ir)|\lesssim_{n,a}
  \frac{M}{(1-r^2)^{m+1}}.
\]
\end{lemma}

\begin{proof}
In the representation in terms of \(f\), let \(z=(1+w)/(1-w)\).
Whenever \(a+\Re z>0\), the bound
\(|f_\ell(u)|\lesssim_n Me^{-au}\) gives
\begin{align*}
  |F_\ell(y)|
  &\lesssim_n
  \frac{M|1-w|^{-h-d}}{\Gamma(m+1)q^{m+1}}
  \int_0^\infty u^m e^{-(a+\Re z)u}\,du\\
  &=\frac{M|1-w|^d}
          {\bigl[q(a+\Re z)|1-w|^2\bigr]^{m+1}},
\end{align*}
where we used \(2(m+1)-(h+d)=d\). Since
\(\Re z=(1-|w|^2)/|1-w|^2\) and \(y=qw\), we have
\begin{equation}\label{e:charts}
  (a+\Re z)|1-w|^2
  =(1+a)\left(S-\frac{2a}{b}\Re y\right).
\end{equation}
Thus the quantity in brackets is \(bS-2a\Re y\). The representation
in terms of \(\widehat f\) replaces \(w\) by \(-w\) and gives
\(bS+2a\Re y\). We use the first representation when \(\Re y\le0\)
and the second when \(\Re y\ge0\). In both cases the resulting
denominator is \((bS+aT)^{m+1}\), and the numerator is bounded by
\(M(1+q^{-1})^d\). This proves \eqref{e:direct-pointwise}.

On the circle \(y=re^{i\theta}\), the denominator in
\eqref{e:direct-pointwise} is
\[
  \bigl[b(1-r^2)+2ar|\cos\theta|\bigr]^{m+1}.
\]
Thus the upper bound is largest at \(y=\pm ir\), where it contains
the factor \(b^{-(m+1)}\). Since \(0<b<1\) and \(m+1=h/2+d\),
this factor grows exponentially with \(h\).

To improve the estimate there, observe that \(bS+aT\) is the scalar product of \((S,T)\) with the unit vector \((b,a)\). The length of \((S,T)\) is itself the modulus of a holomorphic function, since
\[
  S^2+T^2=|1+y^2|^2.
\]
Moreover,
\[
  |1+y^2|^2-(bS+aT)^2=(aS-bT)^2.
\]
Consequently, on the two arcs \(T=(a/b)S\), the denominator
already obtained in \eqref{e:direct-pointwise} agrees with the
one in \eqref{e:lens-pointwise}. These arcs enclose the region
\begin{equation}\label{Region}
  \Omega=\{\,|y|<1:T<(a/b)S\,\}
\end{equation}
and meet at \(y=\pm i\). Put
\[
  U_\ell(y)=(1+y^2)^{m+1}F_\ell(y).
\]
Since \(\Re(1+y^2)>0\) for \(|y|<1\), the power has a holomorphic
branch with value one at \(y=0\). On both boundary arcs,
\eqref{e:direct-pointwise} gives \(|U_\ell(y)|\lesssim_{n,a}M\).

It remains to account for the two endpoints \(y=\pm i\).
For each fixed \(\ell\), the function \(U_\ell\) is bounded in
\(\Omega\) by \eqref{e:direct-pointwise}, since
\[
  \frac{|1+y^2|}{bS+aT}
  \le\frac{S+T}{bS+aT}\le\frac1{\min(a,b)}.
\]
Hence, for every \(\varepsilon>0\), the holomorphic function
\((1+y^2)^\varepsilon U_\ell(y)\) tends to zero at both endpoints.
On the two boundary arcs its modulus is at most
\(2^\varepsilon C_{n,a}M\). The maximum modulus principle gives
the same bound throughout \(\Omega\). Letting
\(\varepsilon\downarrow0\) proves \eqref{e:lens-pointwise}.
At \(y=\pm ir\), we have \(1+y^2=1-r^2\), which gives the
asserted bound on the imaginary axis.
\end{proof}

We also need a joint version of Lemma~\ref{l:pointwise}, since
\eqref{Main} involves a sum of squares over the spherical harmonic
indices. Squaring the individual estimates and adding them would
introduce the number of indices in the sum. To retain the joint
control supplied by \eqref{e:circle}, we sum before estimating
the radial integral. For convenience, write the two denominators
from Lemma~\ref{l:pointwise} as
\begin{equation}\label{e:D}
  D(y)=
  \begin{cases}
    |1+y^2|, & T\le(a/b)S,\\
    bS+aT,   & T>(a/b)S.
  \end{cases}
\end{equation}

\begin{lemma}\label{l:vector}
Fix \(k\), and let \(I\) be a nonempty set of indices \(\ell=(h,p)\)
occurring in the expansion of \(P_k f\). Put
\[
  m_0=\min_{\ell\in I}m_\ell,\qquad
  m_1=\max_{\ell\in I}m_\ell,
\]
and define
\[
  \rho_m(s)=\frac{s^m e^{-s}}{\Gamma(m+1)},\qquad
  K_I=\int_0^\infty\max_{\ell\in I}\rho_{m_\ell}(s)\,ds.
\]
Then
\begin{equation}\label{e:KI}
  K_I\lesssim 1+\frac{m_1-m_0}{\sqrt{1+m_0}},
\end{equation}
and, for every \(|y|<1\),
\begin{equation}\label{e:vector}
  \sum_{\ell\in I}
    D(y)^{2(m_\ell+1)}|F_\ell(y)|^2
  \lesssim_{n,a}M^2K_I.
\end{equation}
Moreover, if \(0<R_1<R_2<(1-b)/a\), then
\begin{equation}\label{e:compact}
  \sum_{\ell\in I}\sup_{|y|\le R_1}|U_\ell(y)|^2
  \lesssim_{n,a,R_1,R_2}M^2K_I,
  \qquad U_\ell(y)=(1+y^2)^{m_\ell+1}F_\ell(y).
\end{equation}
\end{lemma}

\begin{proof}
Fix \(y\) and choose the integral representation as in the proof
of Lemma~\ref{l:pointwise}. This choice depends only on the sign of
\(\Re y\), so it is the same for every \(\ell\in I\). Write
\(w'=w\), \(g=f\) in the first representation and \(w'=-w\),
\(g=\widehat f\) in the second. Then
\[
  z=\frac{1+w'}{1-w'},\qquad x=a+\Re z>0,\qquad
  qx|1-w'|^2=bS+aT .
\]
This time we keep \(e^{au}g_\ell(u)\) inside the radial integral.
Writing \(m=m_\ell\) and substituting \(s=xu\), we get
\[
  \frac{x^{m+1}}{\Gamma(m+1)}|A_\ell^g(z)|
  \le \int_0^\infty \rho_m(s)
       \bigl|e^{as/x}g_\ell(s/x)\bigr|\,ds .
\]
Since \(\rho_m\) has integral one, Cauchy--Schwarz and the definition
of \(F_\ell\) give
\[
  (bS+aT)^{2(m+1)}|F_\ell(y)|^2
  \le |1-w'|^{2d}
      \int_0^\infty \rho_m(s)
      \bigl|e^{as/x}g_\ell(s/x)\bigr|^2\,ds .
\]
For each \(s\), all components on the right are evaluated at the
same radial argument \(s/x\). We may therefore sum over \(\ell\)
and apply \eqref{e:circle} to obtain
\begin{align}
  \sum_{\ell\in I}(bS+aT)^{2(m_\ell+1)}|F_\ell(y)|^2\lesssim_{n,a}
    \int_0^\infty \max_{\ell\in I}\rho_{m_\ell}(s)
    \sum_{\ell\in I}\bigl|e^{as/x}g_\ell(s/x)\bigr|^2\,ds
    \notag\lesssim_{n,a}M^2K_I .
  \label{e:direct-joint}
\end{align}
All indices of the same spherical harmonic degree give the same
density in the maximum defining \(K_I\).

To prove \eqref{e:KI}, recall that at fixed \(k\) the admissible
degrees \(h\) have the same parity. Thus the distinct values of
\(m=h/2+d-1\) differ by integers. Since
\[
  \frac{\rho_{m+1}(s)}{\rho_m(s)}=\frac{s}{m+1},
\]
the maximum defining \(K_I\) is attained at \(m_0\) for \(s\le m_0\)
and at \(m_1\) for \(s\ge m_1+1\). Each of these two integrals is
at most one. On the intervening interval, Stirling's formula at
\(s=m\) gives
\(\sup_{s>0}\rho_m(s)\lesssim(1+m)^{-1/2}\), also valid for \(m=0\)
since \(\rho_0(s)=e^{-s}\). Hence
\[
  K_I\le 2+C\frac{m_1-m_0+1}{\sqrt{1+m_0}},
\]
which implies \eqref{e:KI}.

To prove \eqref{e:vector}, we follow the argument of
Lemma~\ref{l:pointwise}. Let \(\Omega\) be the region defined
in \eqref{Region} in the proof of that lemma. Outside \(\Omega\),
estimate \eqref{e:vector} follows directly from
\eqref{e:direct-joint}. On the two boundary arcs of \(\Omega\),
where \(bS+aT=|1+y^2|\), the same estimate gives
\[
  \sum_{\ell\in I}|U_\ell(y)|^2\lesssim_{n,a}M^2K_I.
\]
To extend this bound into \(\Omega\), we apply the maximum
principle for subharmonic functions to the entire sum. For \(\varepsilon>0\),
the function
\[
  \sum_{\ell\in I}
    \bigl|(1+y^2)^\varepsilon U_\ell(y)\bigr|^2
\]
is subharmonic, being a finite sum of squared moduli of
holomorphic functions. It tends to zero at \(y=\pm i\), and on
the two arcs it is bounded by \(2^{2\varepsilon}C_{n,a}M^2K_I\).
The maximum principle for subharmonic functions, followed by
\(\varepsilon\downarrow0\), proves \eqref{e:vector} in \(\Omega\).

Finally, the hypothesis \(R_2<(1-b)/a\) gives
\[
  2|\Re y|\le 2R_2<\frac ab(1-R_2^2)
  \le\frac ab(1-|y|^2),\qquad |y|\le R_2.
\]
Thus the closed disk \(|y|\le R_2\) lies in \(\Omega\). By Cauchy's
formula on \(|\zeta|=R_2\), the bound
\(|\zeta-y|\ge R_2-R_1\) for \(|y|\le R_1\), and Cauchy--Schwarz,
\[
  \sup_{|y|\le R_1}|U_\ell(y)|^2
  \le \left(\frac{R_2}{R_2-R_1}\right)^2
      \int_0^{2\pi}|U_\ell(R_2e^{i\theta})|^2
      \,\frac{d\theta}{2\pi}.
\]
Summing over \(\ell\in I\) and applying \eqref{e:vector} on the
outer circle gives \eqref{e:compact}.
\end{proof}

We now use the pointwise estimate of Lemma~\ref{l:pointwise} to
bound each term in \eqref{Main}. For a fixed spherical harmonic
index \(\ell=(h,p)\), we integrate the estimate along a Cauchy
circle whose radius depends on \(m=m_\ell\) and \(j=(k-h)/2\).

\begin{lemma}\label{l:single-coefficient}
Let \(\ell=(h,p)\), \(m=m_\ell\), and \(h+2j=k\). If \(m\ge1/2\),
then
\begin{equation}\label{e:single-coefficient}
  W_{m,j}\bigl|[y^j]F_\ell(y)\bigr|
  \lesssim_{n,a} M
  \left(\frac{j+2m+1}{j+1}\right)^{1/4}.
\end{equation}
If \(m=0\), then \(W_{0,j}=1\) and
\begin{equation}\label{e:single-zero}
  \bigl|[y^j]F_\ell(y)\bigr|
  \lesssim_{n,a} M\log(2+j).
\end{equation}
\end{lemma}

\begin{proof}
By Lemma~\ref{l:pointwise} and the definition of \(D\) in \eqref{e:D}, Cauchy's formula gives, for every \(0<r<1\),
\[
  W_{m,j}\bigl|[y^j]F_\ell(y)\bigr|
  \lesssim_{n,a} M W_{m,j}r^{-j}
  \int_0^{2\pi}D(re^{i\theta})^{-(m+1)}\,\frac{d\theta}{2\pi}.
\]
On this circle, write \(S=1-r^2\). The maximum of \(D^{-(m+1)}\) is \(S^{-(m+1)}\), attained at \(y=\pm ir\).
Factoring this maximum out of the integral gives
\begin{equation}\label{e:cauchy-radial-angular}
  W_{m,j}\bigl|[y^j]F_\ell(y)\bigr|
  \lesssim_{n,a} M W_{m,j}
  \underbrace{r^{-j}(1-r^2)^{-(m+1)}}_{\text{radial factor}}
  \underbrace{\int_0^{2\pi}
    \left(\frac{S}{D(re^{i\theta})}\right)^{m+1}
    \frac{d\theta}{2\pi}}_{\text{angular average}}.
\end{equation}
We first estimate the angular average for arbitrary \(0<r<1\)
and then choose \(r\) to minimize the radial factor. On the circle
\(y=re^{i\theta}\), set
\[
  v=\frac{T}{S}=\frac{2r|\cos\theta|}{1-r^2}.
\]
Dividing both expressions in \eqref{e:D} by \(S\), we obtain
\[
  \frac{D(re^{i\theta})}{S}=d_a(v),\qquad
  d_a(v)=
  \begin{cases}
    \sqrt{1+v^2}, & 0\le v\le a/b,\\
    b+av,         & v>a/b.
  \end{cases}
\]
Since the integrand depends on \(\theta\) only through
\(|\cos\theta|\), the four quadrants contribute equally. Setting
\(t=\pi/2-\theta\) in the first quadrant gives
\[
  \int_0^{2\pi}
  \left(\frac{S}{D(re^{i\theta})}\right)^{m+1}
  \frac{d\theta}{2\pi}
  =\frac{2}{\pi}\int_0^{\pi/2}
    d_a\!\left(\frac{2r\sin t}{S}\right)^{-(m+1)}\,dt.
\]
Since \(\sin t\ge 2t/\pi\) on \([0,\pi/2]\) and
\(d_a^{-(m+1)}\) is decreasing, we obtain
\[
\begin{aligned}
  \frac{2}{\pi}\int_0^{\pi/2}
    d_a\!\left(\frac{2r\sin t}{S}\right)^{-(m+1)}\,dt\le \frac{2}{\pi}\int_0^{\pi/2}
    d_a\!\left(\frac{4rt}{\pi S}\right)^{-(m+1)}\,dt= \frac{S}{2r}\int_0^{2r/S}d_a(v)^{-(m+1)}\,dv,
\end{aligned}
\]
where the last equality follows from the substitution
\(v=4rt/(\pi S)\).
For \(0\le v\le a/b\), we have \(1+v^2\le b^{-2}\), and hence
\[
  \log d_a(v)
  =\frac12\int_0^{v^2}\frac{ds}{1+s}
  \ge \frac{b^2}{2}\,v^2.
\]
 Hence the integral over this part is bounded by
\[
  \int_0^\infty e^{-c_a(m+1)v^2}\,dv
  \lesssim_a (m+1)^{-1/2}.
\]
For \(m\ge1/2\), the remaining part is bounded by
\[
  \int_{a/b}^\infty (b+av)^{-m-1}\,dv
  =\frac{b^m}{am}\lesssim_a (m+1)^{-1/2}.
\]
Combining the estimates on the two ranges of \(v\), we obtain
\begin{equation}\label{e:angular-average}
  \int_0^{2\pi}
  \left(\frac{S}{D(re^{i\theta})}\right)^{m+1}
  \frac{d\theta}{2\pi}
  \lesssim_a \frac{S}{r\sqrt{m+1}},
  \qquad 0<r<1,\quad m\ge\tfrac12.
\end{equation}
For \(m=0\), observe that \(d_a(v)\ge b+av\) for all \(v\ge0\), thus integration of \((b+av)^{-1}\) up to \(2r/S\)
gives instead
\begin{equation}\label{e:angular-zero}
  \int_0^{2\pi}\frac{S}{D(re^{i\theta})}\,
  \frac{d\theta}{2\pi}
  \lesssim_a
  \frac{S}{r}\log(2+r/S).
\end{equation}

We next choose the radius \(r\) to minimize the radial factor in
\eqref{e:cauchy-radial-angular}. For \(j\ge1\), logarithmic differentiation shows that the radial
factor \(r^{-j}(1-r^2)^{-(m+1)}\) is minimized at
\[
  r^2=r_{m,j}^2=\frac{j}{j+2m+2}=\frac{j}{2L-j},
  \qquad S=1-r^2=\frac{2(m+1)}{j+2m+2}.
\]
Substituting this radius into the radial factor and applying
Stirling's formula gives
\begin{equation}\label{e:stir}
  \begin{aligned}
    & W_{m,j}r^{-j}S^{-(m+1)}\\
    &=
    2^m\Gamma(m+1)
    \sqrt{\frac{\Gamma(j+1)}{\Gamma(j+2m+1)}}
    \left(\frac{j+2m+2}{j}\right)^{j/2}
    \left(\frac{j+2m+2}{2(m+1)}\right)^{m+1}\\
    &\lesssim
    \frac{(j+1)^{1/4}(j+2m+1)^{3/4}}{\sqrt{m+1}}.
  \end{aligned}
\end{equation}

For \(m\ge\tfrac12\), the angular estimate \eqref{e:angular-average}
at this radius gives the factor
\[
  \frac{S}{r\sqrt{m+1}}
  =\frac{2\sqrt{m+1}}{\sqrt{j(j+2m+2)}}.
\]
Combining this with \eqref{e:stir}, we obtain
\begin{equation}\label{e:one}
  \begin{aligned}
    W_{m,j}r^{-j}\int_0^{2\pi}
      \frac{D(re^{i\theta})^{-(m+1)}}{2\pi}\,d\theta
    &=
    W_{m,j}r^{-j}S^{-(m+1)}
    \int_0^{2\pi}
      \left(\frac{S}{D(re^{i\theta})}\right)^{m+1}
      \frac{d\theta}{2\pi}\\
    &\lesssim_a
    \left(\frac{j+2m+1}{j+1}\right)^{1/4}.
  \end{aligned}
\end{equation}
For \(j=0\), set \(r_{m,0}=0\) and interpret \(r^0=1\).
Then \(S=D(0)=1\), and both \eqref{e:stir} and \eqref{e:one}
follow from \(W_{m,0}\lesssim(m+1)^{1/4}\). Cauchy's estimate
now gives \eqref{e:single-coefficient}.

Finally, if \(m=0\) and \(j\ge1\), then \(W_{0,j}=1\),
\(S=2/(j+2)\), \(r\ge1/\sqrt3\), and
\(r^{-j}=(1+2/j)^{j/2}\le e\). Thus \eqref{e:angular-zero} gives
\[
  \bigl|[y^j]F_\ell(y)\bigr|
  \lesssim_{n,a} M r^{-j-1}\log(2+r/S)
  \lesssim_{n,a} M\log(2+j).
\]
For \(m=j=0\), the same bound follows by evaluating \(F_\ell\) at
the origin.
\end{proof}

With these estimates in hand, we now prove
Lemma~\ref{l:taylor-square-sum}, which will complete the proof
of the upper bound in the theorem.

\begin{proof}[Proof of Lemma~\ref{l:taylor-square-sum}]
Squaring the estimates in Lemma~\ref{l:single-coefficient} gives
a bound for each summand in \eqref{Main}. For fixed \(h\), this
bound is the same for all \(1\le p\le D_h\), so summing it directly
over \(p\) would introduce a factor \(D_h\). To control the full
sum, we combine the preceding circle estimates with the joint
bounds \eqref{e:vector} and \eqref{e:compact}.

The choice of radius requires some care. The radius \(r_{m,j}\)
used in Lemma~\ref{l:single-coefficient} depends on \(j\), while
\eqref{e:vector} controls all components at a common point \(y\).
Thus, to apply \eqref{e:vector} on a Cauchy circle, the indices
being summed must share the same radius.

We divide the proof according to the size of the radial index \(j\).
For small \(j\), all the minimizing circles lie in a fixed smaller
disk. Since the supremum in \eqref{e:compact} is taken separately
for each component, each index can use its own minimizing radius.
For larger \(j\), we group nearby spherical harmonic degrees and
use one radius for each group. We shall show that this choice
increases the radial factor by at most a constant independent of
\(k\) and of the group.
Since \(m=(h+n-2)/2\) is a nonnegative integer or half-integer,
we divide the proof into two cases, \(m\ge\tfrac12\) and \(m=0\).

\paragraph{\textbf{Case 1: \(m\ge\tfrac12\).}}
In this case, we distinguish two subcases according to the size
of the radial index \(j\) relative to \(L\).

\paragraph{\textbf{Subcase 1: Small radial indices.}}
Fix \(0<R_1<R_2<(1-b)/a\) and
\(0<\eta<\min\{1/4,R_1^2\}\), depending only on \(a\).
If \(j\le\eta L\), then
\[
  r_{m,j}^2=\frac{j}{2L-j}
  \le\frac{\eta}{2-\eta}<R_1^2 .
\]
On the disk \(|y|\le R_1\), we have \(D(y)=|1+y^2|\). Hence, by
the definition of \(U_\ell\),
\[
  |F_\ell(y)|=D(y)^{-(m+1)}|U_\ell(y)|.
\]
For \(j\ge1\), take \(r=r_{m,j}\). Since \(r\le R_1\), Cauchy's
formula and the preceding identity give
\begin{align*}
  W_{m,j}\bigl|[y^j]F_\ell(y)\bigr|
  &\le W_{m,j}r^{-j}
       \int_0^{2\pi}|F_\ell(re^{i\theta})|\,
       \frac{d\theta}{2\pi}\\
  &= W_{m,j}r^{-j}
       \int_0^{2\pi}
       \frac{|U_\ell(re^{i\theta})|}
            {D(re^{i\theta})^{m+1}}\,
       \frac{d\theta}{2\pi}\\
  &\le \sup_{|y|\le R_1}|U_\ell(y)|
       \left(
       W_{m,j}r^{-j}\int_0^{2\pi}
       \frac{1}{D(re^{i\theta})^{m+1}}\,
       \frac{d\theta}{2\pi}
       \right).
\end{align*}
At the chosen radius \(r=r_{m,j}\), the factor in parentheses is
bounded by \eqref{e:one}. Thus, for \(m\ge1/2\),
\begin{equation}\label{e:edgeone}
  W_{m,j}\bigl|[y^j]F_\ell(y)\bigr|
  \lesssim_a
  \left(\frac{j+2m+1}{j+1}\right)^{1/4}
  \sup_{|y|\le R_1}|U_\ell(y)|.
\end{equation}
For \(j=0\), the same estimate follows by evaluating at the origin,
since \(F_\ell(0)=U_\ell(0)\) and \(W_{m,0}\lesssim(m+1)^{1/4}\).

Group these indices according to \(J\le j+1<2J\), where
\(J=1,2,4,\ldots\). In each nonempty group \(I\),
\(m+1=L-j\asymp L\) and \(m_1-m_0\le J\). Squaring
\eqref{e:edgeone}, summing over \(I\), and applying
\eqref{e:compact} and \eqref{e:KI} give
\begin{equation}\label{e:edgesum}
  \sum_{\ell\in I}W_{m,j}^2
       \bigl|[y^j]F_\ell(y)\bigr|^2
  \lesssim_{n,a}
  M^2\left(\frac LJ\right)^{1/2}
       \left(1+\frac J{\sqrt L}\right)
  =M^2\left(\sqrt{\frac LJ}+\sqrt J\right).
\end{equation}
Summing over dyadic \(J\le1+\eta L\) gives \(O_{n,a}(M^2\sqrt L)\).
Indeed, the sum of the first terms is controlled by its first term,
and the sum of the second terms by its last term.

\paragraph{\textbf{Subcase 2: The remaining radial indices.}}
We now consider the indices \(\ell=(h,p)\) for which
\(j=(k-h)/2>\eta L\).
Since \(m_\ell+1=L-j\), we group these indices according to
\begin{equation}\label{e:squareblock}
  v^2\le m_\ell+1<(v+1)^2,\qquad v=1,2,\ldots .
\end{equation}
In a nonempty group \(I\), let \(m_0\) be the smallest value of
\(m\) and put \(j_0=L-1-m_0\). The width of the group is
\(O(\sqrt{m_0+1})\), so \eqref{e:KI} gives \(K_I\lesssim1\).
We use the common radius \(r=r_{m_0,j_0}\) throughout this group.
Since \(j_0>\eta L\),
\[
  r\gtrsim_a1,\qquad S=1-r^2\asymp\frac{m_0+1}{L}.
\]

In each group, we first estimate how much the radial factor in
\eqref{e:cauchy-radial-angular} increases when we replace the
individual minimizing radii \(r_{m,j}\) by the common radius
\(r_{m_0,j_0}\). Using \(j>\eta L\) and
\(r_{m,j}^2=j/(2L-j)\), a direct calculation (by taking the logarithm of the ratio) gives
\[
  \frac{r^{-j}(1-r^2)^{-(m+1)}}
       {r_{m,j}^{-j}(1-r_{m,j}^2)^{-(m+1)}}
  \le \exp\!\left(C_a\frac{(m-m_0)^2}{m_0+1}\right)
  \lesssim_a 1,
\]
where the last bound follows from the group width
\(m-m_0\lesssim\sqrt{m_0+1}\). Combining the preceding comparison with \eqref{e:stir}, and using
\(j+1\le L\), \(j+2m+1=L+m\le 2L\), and \(m\ge m_0\), we obtain
\begin{equation}\label{e:common}
  W_{m,j}r^{-j}S^{-(m+1)}
  \lesssim_a
  \frac{(j+1)^{1/4}(j+2m+1)^{3/4}}{\sqrt{m+1}}
  \leq 2^{3/4}\frac{L}{\sqrt{m_0+1}}
\end{equation}
uniformly over the group.

We now apply the joint pointwise estimate \eqref{e:vector} from
Lemma~\ref{l:vector} at each point \(y=re^{i\theta}\) of the common circle before integrating in \(\theta\). Since \(0<S/D(y)\le1\) and \(m_\ell\ge m_0\) for every
\(\ell\in I\), we have
\begin{align*}
  \left(\sum_{\ell\in I}S^{2(m_\ell+1)}|F_\ell(y)|^2\right)^{1/2}\le
  \left(\frac{S}{D(y)}\right)^{m_0+1}
  \left(\sum_{\ell\in I}D(y)^{2(m_\ell+1)}
        |F_\ell(y)|^2\right)^{1/2}\lesssim_{n,a}
  M\left(\frac{S}{D(y)}\right)^{m_0+1},
\end{align*}
where the last inequality follows from \eqref{e:vector}
and \(K_I\lesssim1\).
On the common circle \(y=re^{i\theta}\), Cauchy's formula and the
triangle inequality for the Euclidean norm give
\begin{align*}
  &\left(\sum_{\ell\in I} W_{m,j}^2
    \bigl|[y^j]F_\ell(y)\bigr|^2\right)^{1/2}\\
  &\quad\le
    \int_0^{2\pi}
    \left(\sum_{\ell\in I}
      \bigl|W_{m,j}r^{-j}F_\ell(re^{i\theta})\bigr|^2
    \right)^{1/2}\frac{d\theta}{2\pi}\\
  &\quad\lesssim_a
    \frac{L}{\sqrt{m_0+1}}
    \int_0^{2\pi}
    \left(\sum_{\ell\in I}
      S^{2(m_\ell+1)}|F_\ell(re^{i\theta})|^2
    \right)^{1/2}\frac{d\theta}{2\pi}\\
  &\quad\lesssim_{n,a}
    \frac{ML}{\sqrt{m_0+1}}
    \int_0^{2\pi}
    \left(\frac{S}{D(re^{i\theta})}\right)^{m_0+1}
    \frac{d\theta}{2\pi}.
\end{align*}
Here we used \eqref{e:common} in the second inequality and the
preceding joint pointwise estimate in the third. Applying
\eqref{e:angular-average} with \(m=m_0\), we conclude that
\[
  \left(\sum_{\ell\in I} W_{m,j}^2
    \bigl|[y^j]F_\ell(y)\bigr|^2\right)^{1/2}
  \lesssim_{n,a}
  \frac{ML}{\sqrt{m_0+1}}\,
  \frac{S}{r\sqrt{m_0+1}}
  =M\frac{LS}{r(m_0+1)}
  \lesssim_a M,
\]
since \(S\le 2(m_0+1)/L\) and \(r\ge\sqrt{\eta/(2-\eta)}\).
Thus each group contributes \(O_{n,a}(M^2)\) to the square sum.
If the group indexed by \(v\) in \eqref{e:squareblock} is nonempty, then \(v^2\le m+1=L-j\le L\) for some index in that group. Hence \(1\le v\le\lfloor\sqrt L\rfloor\), so there are at most \(\lfloor\sqrt L\rfloor\) nonempty groups. Their total contribution is \(O_{n,a}(M^2\sqrt L)\).

\paragraph{\textbf{Case 2: The index \(m=0\).}}
Since \(m=(h+n-2)/2\), the case \(m=0\) occurs precisely when
\(n=2\) and \(h=0\). Then \(k=h+2j=2j\), so only even \(k\)
contribute, with a single radial component corresponding to
\(j=k/2\). For \(j\ge1\), take \(r=r_{0,j}\), so that
\[
  W_{0,j}=1,\qquad S=\frac2{j+2},\qquad
  r\ge\frac1{\sqrt3},\qquad r^{-j}\le e.
\]
Applying \eqref{e:vector} for this single index and integrating
by \eqref{e:angular-zero}, we find
\[
  W_{0,j}\bigl|[y^j]F_{(0,1)}(y)\bigr|
  \lesssim_a M r^{-j}S^{-1}\frac Sr\log(2+r/S)
  \lesssim_a M\log(2+j).
\]
Its square is \(O_a(M^2\sqrt L)\), since
\(\log^2(2+j)\lesssim\sqrt{1+j}\).

Combining the estimates from the two subcases of Case~1 with the bound in Case~2 gives \eqref{Main} and completes the proof.
\end{proof}

\section{Optimality}
In this section, we establish the optimality of both the polynomial exponent and the exponential decay rate in our main theorem. We first construct a function that establishes the optimality of both the polynomial exponent and the exponential decay rate in dimension one, as well as the optimality of the exponential decay rate in higher dimensions.

\begin{proposition}\label{l:exponential-optimality}
Let \(n\ge1\) and \(0<a<1\). Set
\[
  A=a+i\sqrt{1-a^2},\qquad G(x)=e^{-A|x|^2/2}.
\]
Then \(G\in\HH\) with \(M_a(G)=1\). Moreover, for every \(j\ge1\),
\[
  \|P_{2j}G\|_2
  \asymp_a E_{2j}^{-1/4}e^{-tE_{2j}/2},
  \qquad n=1,
\]
and
\[
  \|P_{2j}G\|_2
  \gtrsim_{n,a} E_{2j}^{-1/4}e^{-tE_{2j}/2},
  \qquad n\ge2.
\]
In particular, for every \(n\ge1\), \(t'>t\), and
\(\gamma\in\R\),
\[
  \lim_{j\to\infty}
  \frac{\|P_{2j}G\|_2}
       {E_{2j}^{\gamma}e^{-t'E_{2j}/2}}
  =\infty.
\]
\end{proposition}

\begin{proof}
Since \(1/A=\overline A\) and \(|A|=1\), the Gaussian Fourier
transform formula gives
\[
  \widehat G(\xi)
  =A^{-n/2}e^{-\overline A|\xi|^2/2}.
\]
Consequently,
\[
  |G(x)|=e^{-a|x|^2/2},\qquad
  |\widehat G(\xi)|=e^{-a|\xi|^2/2},
\]
and hence \(M_a(G)=1\).

We first consider the one-dimensional case. Put
\(B=(1-A)/(1+A)\). Since \(\Re(1+A)=1+a>0\), the Gaussian
integral formula gives
\begin{align*}
  \int_\R e^{-(1+A)x^2/2}e^{2xz-z^2}\,dx
  =e^{-z^2}\sqrt{\frac{2\pi}{1+A}}
    \exp\left(\frac{2z^2}{1+A}\right)=\sqrt{\frac{2\pi}{1+A}}e^{Bz^2}.
\end{align*}
Recall the generating function for the Hermite polynomials
(see \cite[Chapter~1]{Th}),
\[
  e^{2xz-z^2}=\sum_{k=0}^\infty H_k(x)\frac{z^k}{k!}.
\]
Substituting this expansion into the integral on the left-hand
side and expanding the exponential on the right-hand side, we obtain
\[
  \sum_{k=0}^\infty \frac{z^k}{k!}
  \int_\R H_k(x)e^{-(1+A)x^2/2}\,dx
  =\sqrt{\frac{2\pi}{1+A}}
  \sum_{j=0}^\infty\frac{B^j}{j!}z^{2j},
\]
where the interchange of summation and integration is justified
by Gaussian domination locally uniformly in \(z\).
Comparing the coefficients of \(z^{2j}\) in the two power series
above, we obtain
\[
  \int_\R H_{2j}(x)e^{-(1+A)x^2/2}\,dx
  =\sqrt{\frac{2\pi}{1+A}}\frac{(2j)!}{j!}B^j.
\]
Using the normalization of \(\phi_{2j}\) from Section~\ref{sec:intro}, we obtain
\begin{align*}
  (G,\phi_{2j})=\frac{1}{\pi^{1/4}2^j\sqrt{(2j)!}}
    \int_\R H_{2j}(x)e^{-(1+A)x^2/2}\,dx=\frac{1}{\pi^{1/4}}
    \sqrt{\frac{2\pi}{1+A}}\,
    \frac{\sqrt{(2j)!}}{2^j j!}B^j.
\end{align*}
Since
\[
  |1+A|^2=2(1+a),\qquad |1-A|^2=2(1-a),
  \qquad |B|=\sqrt{\frac{1-a}{1+a}}=e^{-2t},
\]
we obtain
\[
  |(G,\phi_{2j})|^2
  =\sqrt{\frac{2\pi}{1+a}}
    \frac{(2j)!}{4^j(j!)^2}e^{-4tj}.
\]
Moreover, since \(G\) is even and \(\phi_{2j+1}\) is odd,
we have \((G,\phi_{2j+1})=0\).

By Stirling's formula,
\[
  \frac{(2j)!}{4^j(j!)^2}\asymp j^{-1/2},
  \qquad j\ge1.
\]
Recalling that \(E_{2j}=4j+1\) in dimension one, we conclude that
\[
  \|P_{2j}G\|_2
  =|(G,\phi_{2j})|
  \asymp_a j^{-1/4}e^{-2tj}
  \asymp_a E_{2j}^{-1/4}e^{-tE_{2j}/2}.
\]

In higher dimensions, we exploit the tensor product structure
of the Hermite functions. Writing \(G_1(x)=e^{-Ax^2/2}\)
for \(x\in\R\), we have
\[
  G(x)=\prod_{i=1}^n G_1(x_i).
\]
Taking the Hermite coefficient corresponding to the multi-index
\((2j,0,\ldots,0)\) and using the one-dimensional estimate above,
we obtain
\begin{align*}
  \|P_{2j}G\|_2\ge |(G,\Phi_{(2j,0,\ldots,0)})|=|(G_1,\phi_{2j})|\,|(G_1,\phi_0)|^{n-1}\gtrsim_{n,a} j^{-1/4}e^{-2tj}\asymp_{n,a} E_{2j}^{-1/4}e^{-tE_{2j}/2},
\end{align*}
where we have used \((G_1,\phi_0)\ne0\) and \(E_{2j}=4j+n\).

Finally, for every \(n\ge1\), \(t'>t\), and \(\gamma\in\R\),
the preceding lower bounds imply that
\[
  \frac{\|P_{2j}G\|_2}
       {E_{2j}^{\gamma}e^{-t'E_{2j}/2}}
  \gtrsim_{n,a}
  E_{2j}^{-\gamma-1/4}e^{(t'-t)E_{2j}/2}
  \longrightarrow\infty
  \qquad\text{as }j\to\infty.
\]
This completes the proof.
\end{proof}

Lemma~\ref{l:exponential-optimality} establishes the optimality
of the polynomial exponent \(-1/4\) in dimension one and of the
exponential decay rate \(t\) in every dimension, even if an
arbitrary polynomial factor is allowed. 

It remains to show that, at this optimal exponential decay rate, the polynomial exponent \((n-1)/4\) is also optimal for every \(n\ge2\). To this end, we construct a function in the Hardy class whose spherical harmonic expansion contains infinitely many distinct degrees. Moreover, the function can be chosen to be real-valued and invariant under the Fourier transform.

\begin{proposition}\label{p:polynomial-optimality}
Let \(n\ge2\) and \(0<a<1\). There exists a real-valued function
\(f\in\HH\) satisfying \(\widehat f=f\) such that, for every
\(\beta<(n-1)/4\),
\[
  \limsup_{k\to\infty}
  E_k^{-\beta}e^{tE_k/2}\|P_kf\|_2=\infty.
\]
In particular, the polynomial exponent \((n-1)/4\) in the
main theorem cannot be improved.
\end{proposition}
We first construct a family of Fourier eigenfunctions and identify
the largest Hermite projection of each member at the exponential
rate appearing in the theorem.

\begin{lemma}\label{l:bessel-fourier-family}
Let \(n\ge2\), \(0<a<1\), and let \(Y_h\) be a real spherical
harmonic of degree \(h\) with
\(\|Y_h\|_{L^2(\mathbb S^{n-1},d\sigma)}=1\).
Put \(\nu=h/2+(n-2)/4\). For \(0<c<1\), define
\[
  g_c(r\omega)
  =\left(\frac{r^2}{2}\right)^{-(n-2)/4}
    e^{-cr^2/2}
    J_\nu\left(\sqrt{1-c^2}\,\frac{r^2}{2}\right)Y_h(\omega).
\]
Then the following assertions hold.

\begin{enumerate}
\item
The function \(g_c\) satisfies
\[
  \widehat g_c=(-i)^h g_c,
  \qquad
  \widehat{\partial_c g_c}=(-i)^h\partial_c g_c.
\]
Moreover, \(g_c\) belongs to the Hardy class \(\HH\) with
parameter \(a\) if and only if \(a\le c<1\).

\item
The nonzero Hermite projections of \(g_c\) are precisely
\(P_{h+4s}g_c\), \(s=0,1,2,\ldots\). In particular, if
\[
  \psi_h(r\omega)
  =\left(\frac{2}{\Gamma(h+n/2)}\right)^{1/2}
    r^h e^{-r^2/2}Y_h(\omega),
\]
then \(P_hg_c=(g_c,\psi_h)\psi_h\), where
\begin{equation}\label{e:gc-lowest}
  (g_c,\psi_h)
  =\frac{2^{(n-2)/4}}{\pi^{1/4}\sqrt{1+c}}
    \left(\frac{\Gamma(\nu+1/2)}{\Gamma(\nu+1)}\right)^{1/2}
    \left(\frac{1-c}{1+c}\right)^{\nu/2}.
\end{equation}

\item
For \(\nu\ge2\), take \(c_h=a+(1-a)/(2\nu)\). Then
\[
  e^{tE_h/2}\|P_hg_{c_h}\|_2
  =\max_{k\ge0}e^{tE_k/2}\|P_kg_{c_h}\|_2
  \asymp_{n,a}h^{-1/4}
  \qquad (h\to\infty).
\]
In fact, the sequence
\(e^{tE_{h+4s}/2}\|P_{h+4s}g_{c_h}\|_2\) is strictly
decreasing in \(s\).

\item
For the same choice \(c_h=a+(1-a)/(2\nu)\), we have
\begin{equation}\label{e:gc-hardy-size}
  M_a(g_{c_h})
  \asymp_{n,a}
  h^{-(n-2)/4-1/3}\|Y_h\|_\infty
  \qquad (h\to\infty).
\end{equation}
Consequently,
\begin{equation}\label{e:gc-normalized-loss}
  \frac{e^{tE_h/2}\|P_hg_{c_h}\|_2}{M_a(g_{c_h})}
  \asymp_{n,a}
  \frac{h^{(n-1)/4-1/6}}{\|Y_h\|_\infty}.
\end{equation}
\end{enumerate}
\end{lemma}

\begin{proof}
We first compute the generating function for the radial coefficients
in the angular component \(Y_h\). Since
\(h/2+n/2-1-(n-2)/4=\nu\), by \eqref{Generating}, the generating function is given by
\[
  B^{g_c}(w)
  =(1-w)^{-h-n/2}\int_0^\infty
    \left(\frac{r^2}{2}\right)^\nu
    \exp\left[-\left(c+\frac{1+w}{1-w}\right)\frac{r^2}{2}\right]
    J_\nu\left(\sqrt{1-c^2}\,\frac{r^2}{2}\right)r\,dr .
\]
For real \(z>\sqrt{1-c^2}\), the Bessel series gives
\begin{equation}\label{e:bessel-laplace}
  \int_0^\infty
    \left(\frac{r^2}{2}\right)^\nu e^{-zr^2/2}
    J_\nu\left(\sqrt{1-c^2}\,\frac{r^2}{2}\right)r\,dr
  =\frac{(2\sqrt{1-c^2})^\nu\Gamma(\nu+1/2)}
         {\sqrt{\pi}\,(z^2+1-c^2)^{\nu+1/2}}.
\end{equation}
Indeed, integrating the term of index \(k\) in the Bessel series
introduces the factor
\[
  \int_0^\infty
    \left(\frac{r^2}{2}\right)^{2\nu+2k}e^{-zr^2/2}\,r\,dr
  =\frac{\Gamma(2\nu+2k+1)}{z^{2\nu+2k+1}}.
\]
The duplication formula for the Gamma function then gives the
binomial series for \((1+(1-c^2)/z^2)^{-\nu-1/2}\).
This series converges absolutely in the stated range, which also
justifies termwise integration.

For real \(w\) near zero, we may substitute
\(z=c+(1+w)/(1-w)\) in \eqref{e:bessel-laplace}, since
\(1+c>\sqrt{1-c^2}\). Using
\[
  \left(c+\frac{1+w}{1-w}\right)^2+1-c^2
  =\frac{2(1+c)+2(1-c)w^2}{(1-w)^2},
  \qquad 2\nu+1=h+n/2,
\]
we obtain
\begin{equation}\label{e:gc-generating}
  B^{g_c}(w)
  =B^{g_c}(0)
    \left(1+\frac{1-c}{1+c}w^2\right)^{-\nu-1/2},
  \qquad
  B^{g_c}(0)
  =\frac{(2\sqrt{1-c^2})^\nu\Gamma(\nu+1/2)}
         {\sqrt{\pi}\,[2(1+c)]^{\nu+1/2}}.
\end{equation}
By holomorphy, the identity holds for complex \(w\) near zero.
The binomial expansion shows that every even Taylor coefficient
is nonzero and every odd Taylor coefficient vanishes. Thus the
radial indices occurring in \(g_c\) are exactly \(j=2s\),
\(s\ge0\). Since the angular factor is \(Y_h\), the corresponding
Hermite indices are \(k=h+2j=h+4s\). The Fourier transform acts
on each of these eigenspaces by the same scalar
\((-i)^{h+4s}=(-i)^h\). Hence
\begin{equation}\label{e:gc-fourier}
  \widehat g_c=(-i)^h g_c.
\end{equation}
Differentiating in \(L^2(\R^n)\) gives the same identity for
\(\partial_c g_c\). The Bessel series near the origin and Gaussian
decay at infinity justify differentiation on every compact
subinterval of \(0<c<1\).

We next determine when \(g_c\in\HH\). By \eqref{e:gc-fourier},
it suffices to check the spatial bound. Near \(r=0\), the
Bessel series and \(\nu-(n-2)/4=h/2\) show that the radial
factor is \(O(r^h)\). At infinity, the fixed-order asymptotic
formula
\[
  J_\nu(x)=\left(\frac{2}{\pi x}\right)^{1/2}
  \left(\cos\left(x-\frac{\pi\nu}{2}-\frac{\pi}{4}\right)
  +O_\nu(x^{-1})\right)
\]
gives
\[
  e^{ar^2/2}|g_c(r\omega)|
  \lesssim_{n,h,c}
  e^{-(c-a)r^2/2}r^{-n/2}\|Y_h\|_\infty,
  \qquad r\ge1.
\]
This proves the Hardy bound for \(c\ge a\), including \(c=a\).
If \(c<a\), choose \(\omega\) with \(Y_h(\omega)\ne0\) and
let \(r\to\infty\) along a sequence on which the cosine in the
asymptotic formula equals one. Along this sequence,
\(e^{ar^2/2}|g_c(r\omega)|\) grows like a positive constant
times \(e^{(a-c)r^2/2}r^{-n/2}\). Thus \(g_c\in\HH\)
precisely when \(c\ge a\).

It remains to compare the sizes of the nonzero projections.
For radial index \(j=0\), the normalization of \(\psi_h\) gives
\[
  (g_c,\psi_h)
  =2^{h/2+n/2-1}
    \left(\frac{2}{\Gamma(h+n/2)}\right)^{1/2}B^{g_c}(0).
\]
Substituting \eqref{e:gc-generating} and applying the duplication
formula to \(\Gamma(h+n/2)=\Gamma(2\nu+1)\) yields
\eqref{e:gc-lowest}.

For general \(s\ge0\), the radial normalization gives
\[
  \|P_{h+4s}g_c\|_2
  =2^{h/2+n/2-1}
    \left(\frac{2(2s)!}{\Gamma(2s+h+n/2)}\right)^{1/2}
    \bigl|[w^{2s}]B^{g_c}(w)\bigr|.
\]
Taking the ratio of two successive terms and using the binomial
expansion in \eqref{e:gc-generating}, we obtain
\[
  \frac{\|P_{h+4s+4}g_c\|_2}{\|P_{h+4s}g_c\|_2}
  =\frac{1-c}{1+c}
    \left(
      \frac{s+1/2}{s+1}\,
      \frac{s+\nu+1/2}{s+\nu+1}
    \right)^{1/2}.
\]
Since \(E_{h+4s+4}-E_{h+4s}=8\) and
\(e^{4t}=(1+a)/(1-a)\), it follows that
\[
  \frac{e^{tE_{h+4s+4}/2}\|P_{h+4s+4}g_c\|_2}
       {e^{tE_{h+4s}/2}\|P_{h+4s}g_c\|_2}
  =
  \frac{1+a}{1-a}\frac{1-c}{1+c}
  \left(
      \frac{s+1/2}{s+1}\,
      \frac{s+\nu+1/2}{s+\nu+1}
  \right)^{1/2}
  <1
\]
whenever \(c\ge a\). In particular, for \(c=c_h\), the largest
weighted projection occurs at \(s=0\).

Since \(c_h-a=(1-a)/(2\nu)\), so the mean value theorem gives
\[
  \left(\frac{1-c_h}{1+c_h}\right)^{\nu/2}
  \asymp_a
  \left(\frac{1-a}{1+a}\right)^{\nu/2}
  =e^{-2t\nu}.
\]
By Stirling's formula, the Gamma quotient in
\eqref{e:gc-lowest}, after taking the square root, is
comparable to \(\nu^{-1/4}\). Since \(E_h/2-2\nu=1\),
we conclude that
\[
  \|P_hg_{c_h}\|_2
  =|(g_{c_h},\psi_h)|
  \asymp_{n,a}h^{-1/4}e^{-tE_h/2}
  \qquad (h\to\infty).
\]

Finally, we estimate \(M_a(g_{c_h})\). Since
\(\widehat g_{c_h}=(-i)^h g_{c_h}\), the two weighted supremum
norms defining \(M_a(g_{c_h})\) coincide. Writing
\(v=\sqrt{1-c_h^2}\,r^2/2\), we therefore have
\[
  M_a(g_{c_h})
  =\|Y_h\|_\infty
   \sup_{v>0}
   \left(\frac{v}{\sqrt{1-c_h^2}}\right)^{-(n-2)/4}
   \exp\left(-\frac{(c_h-a)v}{\sqrt{1-c_h^2}}\right)
   |J_\nu(v)|.
\]
At \(v=\nu\), the exponential factor is bounded below by a
positive constant depending only on \(a\), since
\((c_h-a)\nu=(1-a)/2\) and \(\sqrt{1-c_h^2}\to\sqrt{1-a^2}\).
The turning-point asymptotic
\[
  J_\nu(\nu)\sim 2^{1/3}\operatorname{Ai}(0)\nu^{-1/3}
\]
(see \cite[Eq.~10.19.8]{DLMF}) thus gives
\[
  M_a(g_{c_h})
  \gtrsim_{n,a}\nu^{-(n-2)/4-1/3}\|Y_h\|_\infty.
\]

For the reverse bound, first consider \(v\ge\nu/2\).
Landau's uniform estimate
\(\sup_{v>0}|J_\nu(v)|\lesssim\nu^{-1/3}\)
\cite{Landau2000} gives
\[
  v^{-(n-2)/4}|J_\nu(v)|
  \lesssim_n \nu^{-(n-2)/4-1/3}.
\]
For \(0<v<\nu/2\), the Bessel series and Stirling's formula give
\[
  |J_\nu(v)|
  \le \frac{(v/2)^\nu}{\Gamma(\nu+1)}
       \exp\left(\frac{v^2}{4(\nu+1)}\right)
  \lesssim e^{-\varepsilon\nu}
       \left(\frac{2v}{\nu}\right)^\nu
\]
for some \(\varepsilon>0\), since \((e/4)e^{1/16}<1\).
As \(\nu-(n-2)/4=h/2\ge0\), it follows that
\[
  v^{-(n-2)/4}|J_\nu(v)|
  \lesssim_n
  \nu^{-(n-2)/4}e^{-\varepsilon\nu}
  \left(\frac{2v}{\nu}\right)^{h/2}
  \lesssim_n \nu^{-(n-2)/4-1/3}.
\]
Since \(\nu\asymp_n h\) as \(h\to\infty\), this proves
\eqref{e:gc-hardy-size}. Dividing the estimate in part~(3)
by \eqref{e:gc-hardy-size} gives \eqref{e:gc-normalized-loss}.
\end{proof}

We now use this family to construct a single function in the
Hardy class with large Hermite projections along a sequence of
indices \(h_i\to\infty\). The idea is to choose one function of
each spherical harmonic degree \(h_i\) and sum them with suitable
coefficients. Since the degrees are distinct, testing the sum
against \(\psi_{h_i}\) singles out the contribution of the
\(i\)-th function and gives a lower bound for the norm of its
\(h_i\)-th Hermite projection.

Before forming this sum, we must address the loss in
\eqref{e:gc-normalized-loss}. Even at \(k=h\), where the weighted
projection of \(g_{c_h}\) is largest, normalization by
\(M_a(g_{c_h})\) gives the power \((n-1)/4-1/6\).
The proof of \eqref{e:gc-hardy-size} identifies the source of
this loss: at the turning point, \(J_\nu(\nu)\) has size
\(\nu^{-1/3}\). We therefore modify \(g_{c_h}\) so as to cancel
this contribution while preserving the size of
\((g_{c_h},\psi_h)\). The resulting gain of \(h^{1/6}\) in the
normalized coefficient recovers the desired power \((n-1)/4\).
\begin{lemma}\label{l:turning-point-cancellation}
Under the assumptions of Lemma~\ref{l:bessel-fourier-family},
let \(\nu\ge2\), take \(c_h=a+(1-a)/(2\nu)\), and define
\[
  V_h=g_{c_h}
  +\frac{\sqrt{1-c_h^2}}{\nu}
    \left.\partial_c g_c\right|_{c=c_h}.
\]
Then \(\widehat V_h=(-i)^hV_h\) and
\begin{equation}\label{e:Vh-hardy}
  M_a(V_h)\lesssim_{n,a}\nu^{-n/4}\|Y_h\|_\infty.
\end{equation}
Moreover, the projection onto the eigenspace corresponding to
\(E_h=2h+n\) satisfies
\begin{equation}\label{e:Vh-coefficient}
  \|P_hV_h\|_2
  =|(V_h,\psi_h)|
  \asymp_{n,a}h^{-1/4}e^{-tE_h/2}
  \qquad (h\to\infty).
\end{equation}
Consequently, for all sufficiently large \(h\), the normalized
function \(H_h=V_h/M_a(V_h)\) belongs to \(\HH\), satisfies
\(M_a(H_h)=1\) and \(\widehat H_h=(-i)^hH_h\), and obeys
\begin{equation}\label{e:Hh-normalized-projection}
  e^{tE_h/2}\|P_hH_h\|_2
  =\frac{e^{tE_h/2}|(V_h,\psi_h)|}{M_a(V_h)}
  \gtrsim_{n,a}\frac{h^{(n-1)/4}}{\|Y_h\|_\infty}.
\end{equation}
\end{lemma}

\begin{proof}
By Lemma~\ref{l:bessel-fourier-family}, both \(g_c\) and
\(\partial_cg_c\) are Fourier eigenfunctions with eigenvalue
\((-i)^h\). The same is therefore true of \(V_h\), so it suffices
to estimate \(e^{ar^2/2}|V_h(r\omega)|\).

Write \(v=\sqrt{1-c_h^2}\,r^2/2\) for the argument of the Bessel
function. Differentiating the formula for \(g_c\) gives
\begin{equation}\label{e:Vh}
  V_h(r\omega)
  =\left(\frac{r^2}{2}\right)^{-(n-2)/4}e^{-c_hr^2/2}
    \left[
      \left(1-\frac v\nu\right)J_\nu(v)
      -\frac{c_h}{\sqrt{1-c_h^2}}\frac v\nu J_\nu'(v)
    \right]Y_h(\omega).
\end{equation}
The coefficient of \(J_\nu(v)\) vanishes at \(v=\nu\), the point
that gave the lower bound for \(M_a(g_{c_h})\) in
\eqref{e:gc-hardy-size}. To quantify the resulting improvement,
we claim that
\begin{equation}\label{e:bessel-turning}
  |(\nu-v)J_\nu(v)|+v|J_\nu'(v)|
  \lesssim \sqrt v,
  \qquad \nu\ge2,\quad v\ge\nu/2.
\end{equation}

For real orders, Schl\"afli's representation
\cite[Eq.~10.9.6]{DLMF} gives
\[
  J_\nu(v)
  =\frac1\pi\int_0^\pi\cos(\nu\theta-v\sin\theta)\,d\theta
   -\frac{\sin(\pi\nu)}{\pi}
    \int_0^\infty e^{-\nu s-v\sinh s}\,ds.
\]
Put \(p(\theta)=\nu\theta-v\sin\theta\). Differentiating the first
integral with respect to \(v\) introduces the amplitude
\(\sin\theta\). To estimate its contribution to
\((\nu-v)J_\nu(v)\), write
\[
  \nu-v=p'(\theta)-v(1-\cos\theta).
\]
The integral of \(p'(\theta)\cos p(\theta)\) is the boundary term
\(\sin p(\pi)-\sin p(0)\), which is bounded. It therefore suffices
to show that
\[
  \left|\int_0^\pi e^{ip(\theta)}A(\theta)\,d\theta\right|
  \lesssim v^{-1/2}
\]
for \(A(\theta)=\sin\theta\) and \(A(\theta)=1-\cos\theta\).

On \([\pi/4,3\pi/4]\), the second derivative test applies since
\(p''(\theta)=v\sin\theta\gtrsim v\). On \([3\pi/4,\pi]\),
\(p'\) is monotone and \(p'(\theta)\gtrsim v\), so the first
derivative test gives \(O(v^{-1})\). On each dyadic interval
\([s,2s]\subset(0,\pi/4]\), we have \(p''(\theta)\gtrsim vs\)
and, for either amplitude,
\[
  \sup_{s\le\theta\le2s}|A(\theta)|
  +\int_s^{2s}|A'(\theta)|\,d\theta\lesssim s.
\]
The second derivative test thus gives \(O(v^{-1/2}s^{1/2})\)
on this interval. Summing over the dyadic intervals proves the
desired bound.

The second integral in Schl\"afli's representation is at most
\((\nu+v)^{-1}\), since \(\sinh s\ge s\). Its derivative in
\(v\) has absolute value at most
\[
  \int_0^\infty \sinh s\,e^{-\nu s-v\sinh s}\,ds
  \le \int_0^\infty x e^{-vx}\,dx=v^{-2},
\]
where we used \(x=\sinh s\). Since \(v\ge\nu/2\ge1\), these
bounds prove \eqref{e:bessel-turning}.

We now return to \eqref{e:Vh}. When \(v\ge\nu/2\), the bracket
in that formula is \(O_a(\sqrt v/\nu)\) by
\eqref{e:bessel-turning}. Since \(\sqrt{1-c_h^2}\asymp_a1\)
and \(c_h-a=(1-a)/(2\nu)\), it follows that
\[
  e^{ar^2/2}|V_h(r\omega)|
  \lesssim_{n,a}
  \nu^{-n/4}
  \left(\frac v\nu\right)^{(4-n)/4}
  e^{-(1-a)v/(2\nu)}\|Y_h\|_\infty
  \lesssim_{n,a}\nu^{-n/4}\|Y_h\|_\infty.
\]
The last inequality uses \(v/\nu\ge1/2\).

For \(0<v<\nu/2\), the Bessel series estimate used in the proof
of Lemma~\ref{l:bessel-fourier-family}, together with
\(vJ_\nu'(v)=\nu J_\nu(v)-vJ_{\nu+1}(v)\), gives
\[
  |J_\nu(v)|+\frac v\nu|J_\nu'(v)|
  \lesssim e^{-\varepsilon\nu}
           \left(\frac{2v}{\nu}\right)^\nu
\]
for some \(\varepsilon>0\). Since \(\nu-(n-2)/4=h/2\), we have
\[
  \left(\frac{r^2}{2}\right)^{-(n-2)/4}
  \left(\frac{2v}{\nu}\right)^\nu
  =
  \left(\frac{2\sqrt{1-c_h^2}}{\nu}\right)^{(n-2)/4}
  \left(\frac{2v}{\nu}\right)^{h/2}
  \lesssim_n \nu^{-(n-2)/4}.
\]
The factor \(e^{-\varepsilon\nu}\) supplies the remaining
\(\nu^{-1/2}\). This proves \eqref{e:Vh-hardy}.

It remains to check that the modification preserves the size of
the projection at \(E_h\). The angular factor of \(V_h\) is
\(Y_h\), and the only radial index satisfying \(h+2j=h\) is
\(j=0\). Hence \(P_hV_h=(V_h,\psi_h)\psi_h\).
Logarithmic differentiation of \eqref{e:gc-lowest} gives
\[
  \frac{\partial_c(g_c,\psi_h)}{(g_c,\psi_h)}
  =-\frac{1}{2(1+c)}-\frac{\nu}{1-c^2}.
\]
Substituting this identity into the definition of \(V_h\), we find
\[
  (V_h,\psi_h)
  =(g_{c_h},\psi_h)
   \left(
     1-\frac{1}{\sqrt{1-c_h^2}}
      -\frac{\sqrt{1-c_h^2}}{2\nu(1+c_h)}
   \right).
\]
The factor in parentheses tends to \(1-(1-a^2)^{-1/2}\ne0\).
Thus \eqref{e:Vh-coefficient} follows from the estimate for
\((g_{c_h},\psi_h)\) in Lemma~\ref{l:bessel-fourier-family}.
Finally, dividing \eqref{e:Vh-coefficient} by the upper bound
in \eqref{e:Vh-hardy} and using \(\nu\asymp_n h\) gives
\eqref{e:Hh-normalized-projection}.
\end{proof}

We now use the functions constructed in
Lemma~\ref{l:turning-point-cancellation} to construct a single
Hardy class function and complete the proof of
Proposition~\ref{p:polynomial-optimality}.

\begin{proof}[Proof of Proposition~\ref{p:polynomial-optimality}]
We first choose the spherical harmonics \(Y_h\) so that
\(\|Y_h\|_\infty\) grows sufficiently slowly with \(h\), and then
combine the corresponding normalized functions \(H_h\) into a
single function in \(\HH\).

By \eqref{e:Hh-normalized-projection}, for all sufficiently large
\(h\), the function \(H_h\) satisfies
\[
  e^{tE_h/2}|(H_h,\psi_h)|
  \gtrsim_{n,a}\frac{h^{(n-1)/4}}{\|Y_h\|_\infty}.
\]
We claim that for every \(h\ge1\) we can choose a real spherical
harmonic \(Y_h\) of degree \(h\) with \(\|Y_h\|_2=1\) and
\begin{equation}\label{e:harmonic-sup}
  \|Y_h\|_\infty\lesssim_n\sqrt{\log(2+h)}.
\end{equation}
When \(n=2\), the normalized spherical harmonics
\(Y_h(\theta)=\pi^{-1/2}\cos(h\theta)\) have uniformly bounded
supremum norms.

For \(n\ge3\), let \(\{Y_{h,p}\}_{p=1}^{D_h}\) be a real
orthonormal basis of the spherical harmonics of degree \(h\).
Let \(\varepsilon_1,\ldots,\varepsilon_{D_h}\) be independent
random signs, each taking the values \(1\) and \(-1\) with equal
probability, and set
\[
  Y(\omega)=\frac{1}{\sqrt{D_h}}
    \sum_{p=1}^{D_h}\varepsilon_pY_{h,p}(\omega).
\]
For every choice of signs, \(Y\) is real-valued and
\(\|Y\|_2=1\). The sum \(\sum_{p=1}^{D_h}|Y_{h,p}(\omega)|^2\)
is independent of the choice of orthonormal basis and hence is
rotation invariant. Integrating over the sphere gives
\[
  \sum_{p=1}^{D_h}|Y_{h,p}(\omega)|^2
  =\frac{D_h}{|\mathbb S^{n-1}|}.
\]
Thus, at each fixed \(\omega\), independence and the inequality
\(\cosh x\le e^{x^2/2}\) give
\[
  \mathbb E e^{sY(\omega)}
  =\prod_{p=1}^{D_h}
    \cosh\left(\frac{sY_{h,p}(\omega)}{\sqrt{D_h}}\right)
  \le \exp\left(\frac{s^2}{2|\mathbb S^{n-1}|}\right),
  \qquad s\in\R.
\]
Applying Markov's inequality to \(e^{sY(\omega)}\) and
\(e^{-sY(\omega)}\) and optimizing over \(s>0\), we obtain
\[
  \mathbb P\bigl(|Y(\omega)|>\lambda\bigr)
  \le 2e^{-c_n\lambda^2},\qquad \lambda>0.
\]

To pass from this pointwise estimate to a bound on the whole
sphere, choose a geodesic \(1/(2h)\)-net \(\mathcal N_h\) with
at most \(C_nh^{n-1}\) points. Such a net is obtained by taking
a maximal \(1/(2h)\)-separated set and comparing the volumes of
the disjoint spherical caps of radius \(1/(4h)\). The union bound
gives
\[
  \mathbb P\left(
    \max_{\omega\in\mathcal N_h}|Y(\omega)|>\lambda
  \right)
  \le C_nh^{n-1}e^{-c_n\lambda^2}.
\]
For \(\lambda=C_n'\sqrt{\log(2+h)}\) with \(C_n'\) sufficiently
large, the right-hand side is less than one. We may therefore
choose the signs so that
\[
  \max_{\omega\in\mathcal N_h}|Y(\omega)|
  \le C_n'\sqrt{\log(2+h)}.
\]
Along every unit-speed great circle, \(Y\) is a trigonometric
polynomial of degree at most \(h\). Bernstein's inequality gives
\(\|\nabla_{\mathbb S^{n-1}}Y\|_\infty\le h\|Y\|_\infty\).
Since every point of the sphere lies within distance \(1/(2h)\)
of the net, we obtain
\[
  \|Y\|_\infty
  \le \max_{\omega\in\mathcal N_h}|Y(\omega)|
      +\frac{1}{2h}\|\nabla_{\mathbb S^{n-1}}Y\|_\infty
  \le C_n'\sqrt{\log(2+h)}+\frac12\|Y\|_\infty.
\]
Taking \(Y_h=Y\) proves \eqref{e:harmonic-sup}.

With these choices of \(Y_h\), we deduce from
\eqref{e:Hh-normalized-projection} that
\begin{equation}\label{e:Hh-lower}
  |(H_h,\psi_h)|
  \gtrsim_{n,a}
  \frac{h^{(n-1)/4}}{\sqrt{\log(2+h)}}e^{-tE_h/2}
\end{equation}
for all sufficiently large \(h\). In dimension two, the uniform
bound for the normalized cosines allows us to omit the logarithmic
factor.

Now take \(h_i=2^{i+2}\) and define
\[
  f=\sum_{i=i_0}^\infty \frac{1}{i^2}H_{h_i},
\]
where \(i_0\ge1\) is large enough that \eqref{e:Hh-lower} holds
for every \(i\ge i_0\). Since \(M_a(H_{h_i})=1\), the sum of
the absolute values is bounded pointwise by
\[
  \sum_{i=i_0}^\infty \frac{1}{i^2}|H_{h_i}(x)|
  \le \left(\sum_{i=i_0}^\infty \frac{1}{i^2}\right)
       e^{-a|x|^2/2}.
\]
The series therefore defines a real-valued function and converges
in \(L^1(\R^n)\cap L^2(\R^n)\). Moreover, every \(h_i\) is
divisible by four, so Lemma~\ref{l:turning-point-cancellation}
gives \(\widehat H_{h_i}=H_{h_i}\). Taking the Fourier transform
of the sum yields \(\widehat f=f\), and hence \(f\in\HH\).

It remains to estimate the projections of this fixed function.
For each \(i\), the angular factor of \(\psi_{h_i}\) is
\(Y_{h_i}\). Since \(H_{h_j}\) has angular factor \(Y_{h_j}\),
orthogonality of spherical harmonics of distinct degrees gives
\[
  (H_{h_j},\psi_{h_i})=0\quad(j\ne i),
  \qquad
  (f,\psi_{h_i})=\frac{1}{i^2}(H_{h_i},\psi_{h_i}).
\]
As \(P_{h_i}\psi_{h_i}=\psi_{h_i}\) and \(\|\psi_{h_i}\|_2=1\),
it follows from \eqref{e:Hh-lower} that
\[
  \|P_{h_i}f\|_2
  \ge |(P_{h_i}f,\psi_{h_i})|
  =\frac{1}{i^2}|(H_{h_i},\psi_{h_i})|
  \gtrsim_{n,a}
  \frac{h_i^{(n-1)/4}}{i^2\sqrt{\log(2+h_i)}}e^{-tE_{h_i}/2}.
\]
Finally, \(E_{h_i}=2h_i+n\asymp_n h_i\) and
\(\log(2+h_i)\asymp i\). Thus, for every \(\beta<(n-1)/4\),
\[
  E_{h_i}^{-\beta}e^{tE_{h_i}/2}\|P_{h_i}f\|_2
  \gtrsim_{n,a,\beta}
  \frac{2^{i((n-1)/4-\beta)}}{i^{5/2}}
  \longrightarrow\infty
  \qquad\text{as }i\to\infty.
\]
The same function \(f\) therefore satisfies the asserted
\(\limsup\) estimate for every \(\beta<(n-1)/4\).
\end{proof}

Combining Lemma~\ref{l:exponential-optimality} and
Proposition~\ref{p:polynomial-optimality}, we conclude that both
the exponential decay rate and the polynomial exponent in our
main theorem are optimal.

\section{Gaussian decay under the Hermite evolution}
\label{sec:flow}

In this section, we prove Theorem~\ref{thm:flow}.
Our first objective is to establish the absolute summability
estimate
\[
  \sum_{k=0}^\infty |P_kf(x)|
  \lesssim_{n,a} M_a(f)e^{-\rho|x|^2/2}.
\]
Indeed, since
\[
  U_n(s)f(x)
  =\sum_{k=0}^\infty e^{-iE_ks}P_kf(x),
\]
this estimate immediately implies the desired Gaussian decay
uniformly in time. We shall then establish the optimality of
the Gaussian exponent \(\rho\).

\subsection{The one-dimensional estimate and reduction to a
Fourier series estimate}

We first consider the one-dimensional case, which will also
play an essential role in the higher-dimensional argument.

\begin{lemma}\label{l:flow-one-dimensional}
Let \(0<a<1\) and \(f\in\HH\) on \(\R\). Then
\begin{equation}\label{e:flow-one-dimensional}
  \sum_{j=0}^\infty |(f,\phi_j)\phi_j(r)|
  \lesssim_a M_a(f)e^{-\rho r^2/2},
  \qquad r\in\R.
\end{equation}
\end{lemma}

\begin{proof}
Since the Hermite eigenspaces are one-dimensional, we have
\[
  P_jf(r)=(f,\phi_j)\phi_j(r).
\]
By Theorem~\ref{main},
\[
  |(f,\phi_j)|
  \lesssim_a M_a(f)(1+j)^{-1/4}e^{-tj}.
\]
It follows that
\begin{align*}
  \sum_{j=0}^\infty |P_jf(r)|
  &\lesssim_a M_a(f)
    \sum_{j=0}^\infty
    (1+j)^{-1/4}e^{-tj}|\phi_j(r)|\\
  &\lesssim_a M_a(f)e^{-\rho r^2/2},
\end{align*}
where in the last step we have applied
\cite[Theorem~2]{RR} with \(\kappa=1\) and \(\beta=1/4\)
to the sum over \(j\ge1\) and used
\(\phi_0(r)=\pi^{-1/4}e^{-r^2/2}\).
\end{proof}

We now turn to the case \(n\ge2\). Throughout the remainder
of this section, let \(f\in\HH\) and write \(M=M_a(f)\).
Since the dimension of the eigenspace corresponding to
\(E_k\) increases with \(k\), the above argument does not
apply directly in higher dimensions. We make use of the
fact that, for each fixed \(x\in\R^n\), the functions
\(P_kf(x)\) appear as the Fourier coefficients of the
periodic function \(s\mapsto U_n(s)f(x)\).

More precisely, for a \(2\pi\)-periodic function \(v\), define
its Fourier coefficients and Wiener norm by
\[
  \widehat v(\ell)
  =\frac1{2\pi}\int_0^{2\pi}v(s)e^{-i\ell s}\dd s,
  \qquad
  \norm{v}_{\mathcal A}
  =\sum_{\ell\in\mathbb Z}|\widehat v(\ell)|.
\]
Since \(E_k=2k+n\) are distinct integers, the expansion
\[
  U_n(s)f(x)
  =\sum_{k=0}^\infty e^{-i(2k+n)s}P_kf(x)
\]
suggests that the desired absolute summability estimate can
be obtained by estimating the Wiener norm of
\(s\mapsto U_n(s)f(x)\).

To justify this observation, we first record the regularity
of the solution. By Theorem~\ref{main} and orthogonality,
for every integer \(N\ge0\),
\begin{equation}\label{eq:flowreg}
\begin{aligned}
  \sup_{s\in\R}\norm{(1+H)^NU_n(s)f}_2^2
  &=\sum_{k=0}^\infty
    (1+E_k)^{2N}\norm{P_kf}_2^2\\
  &\lesssim_{n,a}M^2
    \sum_{k=0}^\infty
    (1+E_k)^{2N+(n-1)/2}e^{-tE_k}\\
  &\lesssim_{n,a,N}M^2.
\end{aligned}
\end{equation}
Recall that multiplication by \(x_j\) and differentiation
with respect to \(x_j\) are linear combinations of the Hermite
raising and lowering operators, whose norms on the eigenspace
corresponding to \(E_k\) are \(O_n((1+k)^{1/2})\)
(see \cite[Chapter~1]{Th}).
Moreover, each time derivative introduces a factor
\(-iE_k\) in the Hermite expansion.
It follows that the expansion converges in the Schwartz space,
uniformly in \(s\), together with any fixed number of time
derivatives.

We may therefore compute the time Fourier coefficients term
by term. For every fixed \(x\in\R^n\),
\[
  \frac1{2\pi}\int_0^{2\pi}
  U_n(s)f(x)e^{-i\ell s}\dd s
  =
  \begin{cases}
    P_kf(x),&\ell=-E_k\text{ for some }k\ge0,\\
    0,&\text{otherwise}.
  \end{cases}
\]
Consequently,
\begin{equation}\label{eq:wiener}
  \norm{U_n(\cdot)f(x)}_{\mathcal A}
  =\sum_{k=0}^\infty |P_kf(x)|.
\end{equation}

Thus, to prove \eqref{eq:absflow}, it suffices to establish
\begin{equation}\label{e:wiener-goal}
  \norm{U_n(\cdot)f(x)}_{\mathcal A}
  \lesssim_{n,a}M e^{-\rho|x|^2/2}.
\end{equation}

Our strategy is to reduce the higher-dimensional evolution
to a one-dimensional one and then apply
Lemma~\ref{l:flow-one-dimensional}. As we shall see below,
this reduction involves two Mehler kernels whose amplitudes
contain the factors
\[
  |\sin(2s)|^{-(n-1)/2}
  \quad\text{and}\quad
  |\cos(2s)|^{-(n-1)/2},
\]
respectively. These factors become singular at the times
\[
  D=\frac{\pi}{4}\mathbb Z.
\]
Near these times, we shall instead exploit a weighted
\(L^2\) estimate for the Hermite evolution, which gives a
Gaussian exponent strictly larger than \(\rho\).

Accordingly, we divide the proof of \eqref{e:wiener-goal}
into two cases, according to whether \(s\) is near or away
from \(D\).

\subsection{Gaussian estimates near the Fourier transform times}

We first establish a weighted \(L^2\) estimate near \(D\).
The strict improvement of the Gaussian exponent in the
following lemma will allow us to obtain pointwise estimates
for the solution and its time derivatives.

\begin{lemma}\label{l:flow-near-L2}
There exist \(b>\rho\) and \(0<\delta<\pi/16\), depending
only on \(a\), such that
\begin{equation}\label{eq:nearL2}
  \sup_{\operatorname{dist}(s,D)\le2\delta}
  \norm{e^{b|x|^2/2}U_n(s)f}_2
  \lesssim_{n,a}M.
\end{equation}
\end{lemma}

\begin{proof}
Since \(\rho<a\), we may choose \(c\) such that
\(\rho<c<a\). By \eqref{hardy},
\begin{align*}
  \norm{e^{c|x|^2/2}f}_2^2
  &\le M^2\int_{\R^n}e^{-(a-c)|x|^2}\dd x
  \lesssim_{n,a,c}M^2.
\end{align*}
The same estimate holds for \(\widehat f\).

Taking \(\beta=\alpha/2=\sqrt{2/c}\) in
\cite[Theorem~1.5, (17)]{XWD}, we obtain, for
\(0\le s<\pi/4\),
\begin{align*}
  \left\|
    e^{\frac{c|x|^2}{2(1+\sin(4s))}}U_n(s)f
  \right\|_2
  &\le
  \norm{e^{c|x|^2/2}f}_2^{\mu(s)}
  \norm{e^{c|\xi|^2/2}\widehat f}_2^{1-\mu(s)}\\
  &\lesssim_{n,a,c}M,
\end{align*}
where
\[
  \mu(s)=\frac{\cos(2s)}{\cos(2s)+\sin(2s)}.
\]
Here we have used the identity
\[
  (\cos(2s)+\sin(2s))^2=1+\sin(4s).
\]

Observe that
\[
  \lim_{s\to0}\frac{c}{1+\sin(4s)}=c>\rho.
\]
Taking \(c=(a+\rho)/2\), we may therefore choose
\(0<\delta<\pi/16\) sufficiently small and \(b\) such that
\[
  \rho<b<\frac{c}{1+\sin(8\delta)}.
\]
It follows that
\[
  \sup_{0\le s\le2\delta}
  \norm{e^{b|x|^2/2}U_n(s)f}_2
  \lesssim_{n,a}M.
\]
The corresponding estimate for negative times follows from
\[
  U_n(-s)f=\overline{U_n(s)\overline f},
  \qquad M_a(\overline f)=M_a(f).
\]

To extend this estimate to a neighborhood of every point
of \(D\), recall that
\[
  U_n(\pi/4)=e^{-in\pi/4}\F.
\]
Since the Fourier transform and reflection preserve \(M_a\),
we have
\[
  M_a(U_n(s_0)f)=M_a(f),\qquad s_0\in D.
\]
For \(|s-s_0|\le2\delta\), the group property gives
\[
  U_n(s)f=U_n(s-s_0)U_n(s_0)f.
\]
Applying the preceding estimate with initial datum
\(U_n(s_0)f\) proves \eqref{eq:nearL2}.
\end{proof}

We next pass from the weighted \(L^2\) estimate to the
Wiener norm estimate near \(D\).
Choose a smooth \(2\pi\)-periodic function \(\chi\), with
\(0\le\chi\le1\), such that
\[
  \chi(s)=
  \begin{cases}
    0,&\operatorname{dist}(s,D)\le\delta,\\
    1,&\operatorname{dist}(s,D)\ge2\delta,
  \end{cases}
\]
where \(\delta\) is given by Lemma~\ref{l:flow-near-L2}.
Then
\begin{equation}\label{e:flow-decomposition}
  U_n(s)f(x)
  =(1-\chi(s))U_n(s)f(x)+\chi(s)U_n(s)f(x).
\end{equation}

\begin{lemma}\label{l:flow-near}
For every \(x\in\R^n\),
\begin{equation}\label{eq:flownear}
  \norm{(1-\chi)U_n(\cdot)f(x)}_{\mathcal A}
  \lesssim_{n,a}M e^{-\rho|x|^2/2}.
\end{equation}
\end{lemma}

\begin{proof}
For a twice continuously differentiable \(2\pi\)-periodic
function \(v\), integration by parts twice gives
\[
  |\widehat v(\ell)|
  \le\frac{1}{|\ell|^2}
      \norm{\partial_s^2v}_\infty,
  \qquad \ell\ne0.
\]
Since \(\sum_{\ell\ne0}|\ell|^{-2}<\infty\), it follows that
\begin{equation}\label{e:wiener-derivative}
  \norm v_{\mathcal A}
  \lesssim\norm v_\infty+\norm{\partial_s^2v}_\infty.
\end{equation}
Thus it suffices to establish the Gaussian decay of the
localized solution and its first two time derivatives.

Fix \(\eta\in C_c^\infty(B(0,1))\) equal to one near the
origin. For each \(x\in\R^n\), define
\[
  w_x(s,y)
  =(1-\chi(s))\eta(y-x)U_n(s)f(y).
\]
Since \(\eta(y-x)\) is supported in \(B(x,1)\), we have
\[
  |y|\ge (|x|-1)_+
\]
on its support. Moreover, \(1-\chi(s)\) vanishes whenever
\(\operatorname{dist}(s,D)\ge2\delta\).
Hence Lemma~\ref{l:flow-near-L2} gives
\begin{align*}
  \norm{w_x}_{L^2(\mathbb T\times\R^n)}^2\lesssim
  \int_{\substack{0\le s\le2\pi\\
       \operatorname{dist}(s,D)\le2\delta}}
  \int_{B(x,1)}|U_n(s)f(y)|^2\dd y\dd s\lesssim_{n,a}
  M^2e^{-b(|x|-1)_+^2},
\end{align*}
where \(\mathbb T=\R/(2\pi\mathbb Z)\).
On the other hand, the regularity estimate
\eqref{eq:flowreg} implies that, for every integer \(N\ge0\),
\[
  \norm{w_x}_{H^N(\mathbb T\times\R^n)}
  \lesssim_{n,a,N}M
\]
uniformly in \(x\), since all derivatives of the translated
cutoff \(\eta(\cdot-x)\) are bounded independently of \(x\).

We now interpolate these two estimates. Fix an integer
\(\ell>2+(n+1)/2\). Since \(b>\rho\), we may choose
\(N>\ell\) sufficiently large that
\[
  b\left(1-\frac{\ell}{N}\right)>\rho.
\]
By Sobolev embedding and interpolation,
\begin{align*}
  \max_{0\le j\le2}\norm{\partial_s^j w_x}_\infty
  &\lesssim \norm{w_x}_{H^\ell}\\
  &\lesssim
    \norm{w_x}_2^{1-\ell/N}
    \norm{w_x}_{H^N}^{\ell/N}\\
  &\lesssim_{n,a}
    M\exp\left(
      -\frac b2\left(1-\frac{\ell}{N}\right)
      (|x|-1)_+^2
    \right)\\
  &\lesssim_{n,a}M e^{-\rho|x|^2/2}.
\end{align*}
The last inequality follows from the strict inequality
\(b(1-\ell/N)>\rho\).

Evaluating at \(y=x\), we obtain
\[
  \max_{0\le j\le2}\sup_{s\in\R}
  \left|
    \partial_s^j\bigl((1-\chi(s))U_n(s)f(x)\bigr)
  \right|
  \lesssim_{n,a}M e^{-\rho|x|^2/2}.
\]
Applying \eqref{e:wiener-derivative} completes the proof.
\end{proof}

\subsection{Reduction to one dimension away from the Fourier
transform times}

We now estimate the second term in \eqref{e:flow-decomposition}.
The main observation is that, away from \(D\), the tensor
product structure of the Hermite evolution allows us to
construct a family of one-dimensional Hardy class functions
whose Gaussian bounds are uniform in time.

\begin{lemma}\label{l:flow-reduction}
Let \(m=n-1\). For \(s\in\R\) and \(y\in\R\), define
\[
  g_s(y)=\bigl[U_m(s)f(y,\cdot)\bigr](0).
\]
Then
\begin{equation}\label{e:flow-tensor}
  U_n(s)f(r,0)=[U_1(s)g_s](r),
  \qquad r\in\R.
\end{equation}
Moreover, for \(j=0,1,2\),
\begin{equation}\label{e:flow-hardyuniform}
  \sup_{s\in\R}
  M_a\bigl(\partial_s^j(\chi(s)g_s)\bigr)
  \lesssim_{n,a}M.
\end{equation}
\end{lemma}

\begin{proof}
Writing \(\R^n=\R\times\R^m\), the Hermite operator decomposes
as
\[
  H_n=H_1\otimes I+I\otimes H_m.
\]
Consequently,
\[
  U_n(s)=U_1(s)\otimes U_m(s),
\]
which gives \eqref{e:flow-tensor}.

To prove \eqref{e:flow-hardyuniform}, we first derive integral
representations for \(g_s\) and its one-dimensional Fourier
transform. Let \(\F_1\) and \(\F_m\) denote the Fourier transforms
in the first and the remaining \(m\) variables, respectively.
Since \(U_m(s)\) acts only on the last \(m\) variables, we have
\[
  \widehat g_s(\xi)
  =\bigl[U_m(s)(\F_1f)(\xi,\cdot)\bigr](0).
\]
The Hardy bounds \eqref{hardy} provide Gaussian decay for the
full Fourier transform of \(f\). To exploit this information,
we write
\[
  \F_1f=\F_m^{-1}\widehat f.
\]
Recalling that
\[
  \F_m^{-1}=e^{-im\pi/4}U_m(-\pi/4),
\]
the group property gives
\begin{equation}\label{e:flow-gfourier}
\begin{aligned}
  \widehat g_s(\xi)
  &=\bigl[U_m(s)\F_m^{-1}\widehat f(\xi,\cdot)\bigr](0)\\
  &=e^{-im\pi/4}
    \bigl[U_m(s-\pi/4)\widehat f(\xi,\cdot)\bigr](0).
\end{aligned}
\end{equation}

For \(\sin(2s)\ne0\), Mehler's formula evaluated at the
origin gives
\[
  [U_m(s)h](0)
  =c_m(s)\int_{\R^m}
    e^{i\cot(2s)|z|^2/2}h(z)\dd z,
\]
where
\[
  |c_m(s)|=(2\pi|\sin(2s)|)^{-m/2}.
\]
Applying this formula to \(g_s\) and
\eqref{e:flow-gfourier}, we obtain
\begin{align*}
  g_s(y)
  &=c_m(s)\int_{\R^m}
    e^{i\cot(2s)|z|^2/2}f(y,z)\dd z,\\
  \widehat g_s(\xi)
  &=e^{-im\pi/4}c_m(s-\pi/4)
    \int_{\R^m}
    e^{-i\tan(2s)|z|^2/2}\widehat f(\xi,z)\dd z.
\end{align*}
In particular, the first representation involves \(f\),
while the second involves its full Fourier transform
\(\widehat f\).

By the choice of \(\chi\), both \(|\sin(2s)|\) and
\(|\cos(2s)|\) are bounded below by a positive constant
depending only on \(a\) on the support of \(\chi\).
Thus the two integral kernels, after multiplication by
\(\chi(s)\), together with their first two time derivatives,
are bounded in modulus by
\[
  C_{n,a}(1+|z|^4).
\]
It follows from \eqref{hardy} that, for \(0\le j\le2\),
\begin{align*}
  |\partial_s^j(\chi(s)g_s(y))|
  &\lesssim_{n,a}
    \int_{\R^m}(1+|z|^4)|f(y,z)|\dd z\\
  &\lesssim_{n,a}
    M e^{-ay^2/2}
    \int_{\R^m}(1+|z|^4)e^{-a|z|^2/2}\dd z\\
  &\lesssim_{n,a}M e^{-ay^2/2}.
\end{align*}
Similarly, using the second representation gives
\[
  |\partial_s^j(\chi(s)\widehat g_s(\xi))|
  \lesssim_{n,a}M e^{-a\xi^2/2}.
\]
These two estimates prove \eqref{e:flow-hardyuniform}.
\end{proof}

Although Lemma~\ref{l:flow-reduction} reduces the evolution
to one dimension, the initial datum \(g_s\) still depends
on time. To apply Lemma~\ref{l:flow-one-dimensional} to fixed
initial data, we expand \(\chi(s)g_s\) into a Fourier series
in the time variable. The derivative estimates in
\eqref{e:flow-hardyuniform} ensure that the corresponding
Hardy norms are summable.

\begin{lemma}\label{l:flow-away}
For every \(x\in\R^n\),
\begin{equation}\label{eq:flowaway}
  \norm{\chi U_n(\cdot)f(x)}_{\mathcal A}
  \lesssim_{n,a}M e^{-\rho|x|^2/2}.
\end{equation}
\end{lemma}

\begin{proof}
Since rotations commute with the Hermite operator and preserve
\(M_a\), we may assume that
\(x=(r,0)\in\R\times\R^{n-1}\), where \(r=|x|\).

Let \(g_s\) be as in Lemma~\ref{l:flow-reduction}. For each
\(\ell\in\mathbb Z\), define
\[
  G_\ell(y)
  =\frac1{2\pi}\int_0^{2\pi}
    \chi(s)g_s(y)e^{-i\ell s}\dd s.
\]
We claim that
\begin{equation}\label{e:flow-Gell}
  M_a(G_\ell)
  \lesssim_{n,a}M(1+|\ell|)^{-2}.
\end{equation}
Indeed, for \(\ell\ne0\), integrating by parts twice and
using \eqref{e:flow-hardyuniform}, we obtain
\begin{align*}
  |G_\ell(y)|
  &\le\frac1{2\pi\ell^2}
    \int_0^{2\pi}
    |\partial_s^2(\chi(s)g_s(y))|\dd s\\
  &\lesssim_{n,a}M|\ell|^{-2}e^{-ay^2/2}.
\end{align*}
Moreover, by Fubini's theorem,
\[
  \widehat G_\ell(\xi)
  =\frac1{2\pi}\int_0^{2\pi}
    \chi(s)\widehat g_s(\xi)e^{-i\ell s}\dd s.
\]
The same argument gives
\[
  |\widehat G_\ell(\xi)|
  \lesssim_{n,a}M|\ell|^{-2}e^{-a\xi^2/2}.
\]
For \(\ell=0\), the corresponding bounds follow directly
from \eqref{e:flow-hardyuniform} with \(j=0\).
This proves \eqref{e:flow-Gell}. In particular,
\begin{equation}\label{e:flow-Gsum}
  \sum_{\ell\in\mathbb Z}M_a(G_\ell)
  \lesssim_{n,a}M.
\end{equation}

Since \(\norm{G_\ell}_2\lesssim_a M_a(G_\ell)\), the Fourier
expansion
\[
  \chi(s)g_s
  =\sum_{\ell\in\mathbb Z}e^{i\ell s}G_\ell
\]
converges absolutely in \(L^2(\R)\), uniformly in \(s\).
Applying the unitary operator \(U_1(s)\) and using
\eqref{e:flow-tensor}, we obtain
\begin{align*}
  \chi(s)U_n(s)f(r,0)=\bigl[U_1(s)(\chi(s)g_s)\bigr](r)=\sum_{\ell\in\mathbb Z}
    e^{i\ell s}[U_1(s)G_\ell](r)=\sum_{\ell\in\mathbb Z}\sum_{j=0}^\infty
    e^{i(\ell-2j-1)s}(G_\ell,\phi_j)\phi_j(r).
\end{align*}

We may now apply the one-dimensional estimate
\eqref{e:flow-one-dimensional} to each \(G_\ell\).
Together with \eqref{e:flow-Gsum}, this gives
\begin{align*}
  \sum_{\ell\in\mathbb Z}\sum_{j=0}^\infty
  |(G_\ell,\phi_j)\phi_j(r)|\lesssim_a
    e^{-\rho r^2/2}
    \sum_{\ell\in\mathbb Z}M_a(G_\ell)\lesssim_{n,a}M e^{-\rho r^2/2}.
\end{align*}
The double series therefore converges absolutely for every
\(r\), uniformly in \(s\). Moreover, the preceding
\(L^2\) identity holds pointwise by continuity, as follows
from the exponential decay of the Hermite coefficients and
the polynomial growth of \(\|\phi_j\|_\infty\).

Grouping the terms with the same time frequency
\(p=\ell-2j-1\), we conclude that
\begin{align*}
  \norm{\chi U_n(\cdot)f(r,0)}_{\mathcal A}=\sum_{p\in\mathbb Z}
    \left|
      \sum_{\ell-2j-1=p}
      (G_\ell,\phi_j)\phi_j(r)
    \right|\le\sum_{\ell\in\mathbb Z}\sum_{j=0}^\infty
    |(G_\ell,\phi_j)\phi_j(r)|\lesssim_{n,a}M e^{-\rho r^2/2}.
\end{align*}
This proves \eqref{eq:flowaway}.
\end{proof}

\subsection{Proof of Theorem~\ref{thm:flow}}

We now combine the preceding estimates to prove the Gaussian
decay of the Hermite evolution and establish the optimality
of the exponent \(\rho\).

\begin{proof}[Proof of Theorem~\ref{thm:flow}]
For \(n=1\), the desired estimate follows from
Lemma~\ref{l:flow-one-dimensional}. For \(n\ge2\), combining \eqref{eq:wiener} and
\eqref{e:flow-decomposition} with Lemmas~\ref{l:flow-near}
and~\ref{l:flow-away}, we obtain
\begin{align*}
  \sum_{k=0}^\infty |P_kf(x)|=\norm{U_n(\cdot)f(x)}_{\mathcal A}\le \norm{(1-\chi)U_n(\cdot)f(x)}_{\mathcal A}
      +\norm{\chi U_n(\cdot)f(x)}_{\mathcal A}\lesssim_{n,a}M_a(f)e^{-\rho|x|^2/2}.
\end{align*}
This proves \eqref{eq:absflow}. Estimate \eqref{eq:flow}
now follows from
\[
  \sup_{s\in\R}|U_n(s)f(x)|
  \le\sum_{k=0}^\infty |P_kf(x)|.
\]

To prove the optimality of \(\rho\), consider again the
Gaussian \(G(x)=e^{-A|x|^2/2}\) in
Lemma~\ref{l:exponential-optimality}, where
\(A=a+i\sqrt{1-a^2}\) and \(M_a(G)=1\).
Writing \(d_s=\cos(2s)+iA\sin(2s)\), one readily verifies
that the solution of the Schr\"odinger equation with initial
datum \(G\) is given by
\[
  U_n(s)G(x)
  =d_s^{-n/2}
    \exp\left(
      -\frac{A\cos(2s)+i\sin(2s)}{d_s}
      \frac{|x|^2}{2}
    \right),
\]
where the power of \(d_s\) is determined by continuity from \(d_0=1\).

Using \(|A|=1\) and \(\Re A=a\), a direct calculation gives
\[
  \Re\left(
    \frac{A\cos(2s)+i\sin(2s)}{d_s}
  \right)
  =\frac{a}{|d_s|^2},
\]
and
\begin{align*}
  |d_s|^2=\left(\cos(2s)-\sqrt{1-a^2}\sin(2s)\right)^2
    +a^2\sin^2(2s)=1-\sqrt{1-a^2}\sin(4s).
\end{align*}
It follows that
\[
  |U_n(s)G(x)|
  =|d_s|^{-n/2}
    \exp\left(-\frac{a|x|^2}{2|d_s|^2}\right).
\]
The Gaussian decay exponent is therefore smallest when
\(\sin(4s)=-1\). In particular, at \(s=-\pi/8\),
\[
  \frac{a}{|d_s|^2}
  =\frac{a}{1+\sqrt{1-a^2}}
  =\rho.
\]
Consequently,
\[
  |U_n(-\pi/8)G(x)|
  =(1+\sqrt{1-a^2})^{-n/4}
    e^{-\rho|x|^2/2}.
\]
Thus, for every \(\rho'>\rho\),
\[
  \sup_{x\in\R^n}
  e^{\rho'|x|^2/2}|U_n(-\pi/8)G(x)|
  =\infty,
\]
which proves the optimality of \(\rho\) in \eqref{eq:flow}.
Finally, since
\[
  \sum_{k=0}^\infty|P_kG(x)|
  \ge |U_n(-\pi/8)G(x)|,
\]
the same example establishes the optimality of \(\rho\)
in \eqref{eq:absflow}.
\end{proof}

\begingroup
\small
\setlength{\bibsep}{4pt plus 1pt minus 1pt}

\noindent \textbf{Authors' addresses:}
\medskip

% 第一作者
\noindent LONGBEN WEI, SCHOOL OF MATHEMATICAL SCIENCES, GUIZHOU NORMAL UNIVERSITY, GUIYANG 550025, P.R. CHINA. \\
EMAIL ADDRESS: \texttt{longbenwei51@gmail.com}

\medskip
% 第二作者
\noindent YA QIU, SCHOOL OF MATHEMATICS AND STATISTICS, HUAZHONG UNIVERSITY OF SCIENCE AND TECHNOLOGY, WUHAN 430074, P.R. CHINA. \\
EMAIL ADDRESS: \texttt{2750982904@qq.com}

\medskip
% 第三作者
\noindent HUI XU (CORRESPONDING AUTHOR), SCHOOL OF DATA SCIENCES, ZHEJIANG UNIVERSITY OF FINANCE AND ECONOMICS, HANGZHOU 310018, P.R. CHINA. \\
EMAIL ADDRESS: \texttt{huixu@zufe.edu.cn}

\end{document}